\documentclass[11pt,a4paper]{article}
\usepackage[T1]{fontenc}
\usepackage{lmodern,amsmath,amssymb,amsthm}
\usepackage{microtype,xcolor,geometry,titlesec,fancyhdr}
\usepackage{needspace}
\definecolor{navy}{HTML}{173D63}
\definecolor{link}{HTML}{136667}
\usepackage[colorlinks=true,allcolors=link,bookmarksnumbered=true,
 pdftitle={The upper and lower tails of quadratic Dirichlet L-values at one},
 pdfauthor={Zikang Dong and Ruihua Wang},
 pdfsubject={Relative errors, logarithmic expansions and tail asymmetry},
 bookmarksopen=true,bookmarksopenlevel=1,linktoc=all]{hyperref}
\titleformat{\section}{\color{navy}\large\bfseries}{\thesection.}{.5em}{}
\titleformat{\subsection}{\color{navy}\normalsize\bfseries}{\thesubsection.}{.5em}{}
\titlespacing*{\section}{0pt}{2.7ex plus .5ex minus .3ex}{1.4ex plus .15ex}
\titlespacing*{\subsection}{0pt}{2.2ex plus .4ex minus .2ex}{.8ex}
\allowdisplaybreaks[1]
\numberwithin{equation}{section}
\newtheoremstyle{main}{6pt}{6pt}{\itshape}{}{\bfseries\color{navy}}{.}{.5em}{}
\theoremstyle{main}
\newtheorem{theorem}{Theorem}[section]
\newtheorem{proposition}[theorem]{Proposition}
\newtheorem{lemma}[theorem]{Lemma}
\newtheorem{corollary}[theorem]{Corollary}
\newcommand{\D}{\mathcal D}
\newcommand{\G}{\mathcal G}
\newcommand{\M}{\mathcal M}
\newcommand{\EE}{\mathbb E}
\newcommand{\Prob}{\mathbb P}
\newcommand{\R}{\mathbb R}
\newcommand{\one}{\mathbf 1}
\newcommand{\diag}{\mathfrak D}
\newcommand{\norm}[1]{\left\lVert #1\right\rVert}
\newcommand{\eps}{\varepsilon}
\newcommand{\dd}{\,\mathrm d}
\newcommand{\sech}{\operatorname{sech}}
\ExplSyntaxOn
\seq_new:N \g_paper_names_seq
\seq_new:N \g_paper_emails_seq
\prop_new:N \g_paper_addresses_prop
\RenewDocumentCommand{\author}{m}{\seq_gput_right:Nn \g_paper_names_seq {#1}}
\NewDocumentCommand{\address}{O{}m}{\prop_gput:Nnn \g_paper_addresses_prop {#1}{#2}}
\NewDocumentCommand{\email}{m}{\seq_gput_right:Nn \g_paper_emails_seq {#1}}
\cs_new_protected:Npn \paper_mail:n #1 {\href{mailto:#1}{\texttt{#1}}}
\cs_new:Npn \paper_address:w #1,~#2,~#3\q_stop {#1,\\#2,\\#3}
\NewDocumentCommand{\paperbyline}{}{
  \seq_map_indexed_inline:Nn \g_paper_names_seq {
    \int_compare:nNnT {##1}>{1}{\hfill}
    \begin{minipage}[t]{.485\textwidth}
      \centering
      {\large\scshape ##2\par}
      \vspace{3pt}
      \small
      \parbox[t][3.15\baselineskip][t]{\linewidth}{
        \centering
        \exp_last_unbraced:Ne \paper_address:w
          {\prop_item:Nn \g_paper_addresses_prop {##2}}\q_stop\par
      }\par
      \exp_args:Ne \paper_mail:n {\seq_item:Nn \g_paper_emails_seq {##1}}\par
    \end{minipage}
  }
}
\ExplSyntaxOff

\title{Note on distribution of $L(1,\chi_d)$}
\author{Zikang Dong}
\author{Ruihua Wang}

\address[Zikang Dong]{School of Mathematical Sciences, Soochow University, Suzhou 215006, P. R. China}
\address[Ruihua Wang]{School of Fundamental Sciences, Hainan Bielefeld University of Applied Sciences, Danzhou 578101, P. R. China}

\email{zikangdong@gmail.com}
\email{ruih.wan9@gmail.com}
\begin{document}
\thispagestyle{plain}
\setlength{\abovedisplayskip}{8.5pt plus 2pt minus 3pt}
\setlength{\belowdisplayskip}{\abovedisplayskip}
\pdfbookmark[1]{Title and abstract}{title}
\begin{center}
  \makeatletter
  {\LARGE\bfseries\color{navy}\parbox{.91\linewidth}{\centering\@title}\par}
  \makeatother
  \vspace{12pt}
  \paperbyline
\end{center}
\begin{abstract}
For fundamental discriminants \(1<|d|\le x\), we compare the proportions
\(\Phi_x(\tau)\) and \(\Psi_x(\tau)\) of values of \(L(1,\chi_d)\) above
\(e^\gamma\tau\) and below \(\zeta(2)/(e^\gamma\tau)\) with the corresponding
random Euler product probabilities. For
\mbox{\(0<\tau\le\log_2 x+\log_4 x-12\)} the relative errors are
\(O(e^\tau/(\log x\log_3 x))\). Under GRH they are
\(O(e^\tau/(\log x\log_2 x))\) up to \(\log_2 x+\log_3 x-12\).
We combine a weighted truncation of the moment expansion with
one-sided Fourier approximation.
Three real moments give identical expansions for the logarithms of the
two proportions to every fixed order. By comparing the local factors
one prime at a time, we show that
\[
 \frac{\Psi_x(\tau)}{\Phi_x(\tau)}-1
 \sim \frac{8e^\gamma G_{\rm Cat}}{\pi}\,\frac{e^{-\tau}}{\tau},
\]
where \(G_{\rm Cat}\) is Catalan's constant, as \(\tau\to\infty\) with
\(\tau e^{2\tau}=o(\log x\log_3 x)\), or \(o(\log x\log_2 x)\) under GRH.
\end{abstract}

\begingroup
  \linespread{.95}\small
  \setlength{\parskip}{0pt}
  \pdfbookmark[1]{Contents}{contents}
  \tableofcontents
\endgroup
\clearpage

\section{Introduction}\label{intro}
Let \(\D(x)\) denote the fundamental discriminants \(d\) with
\(1<|d|\le x\), and write \(\chi_d(n)=(d/n)\) for the primitive
quadratic character associated with \(d\). We have \(L(1,\chi_d)>0\).
Following Granville and
Soundararajan \cite{GS}, for \(\tau>0\) define
\begin{align*}
 \Phi_x(\tau)&=\frac{1}{|\D(x)|}
    \#\{d\in\D(x):L(1,\chi_d)>e^\gamma\tau\},\\
 \Psi_x(\tau)&=\frac{1}{|\D(x)|}
    \#\biggl\{d\in\D(x):L(1,\chi_d)<\frac{\zeta(2)}{e^\gamma\tau}\biggr\},
\end{align*}
where \(\gamma\) is Euler's constant. Our estimates allow either
convention at equality. The normalization of the lower tail follows from
\[
 \left(1-\frac1p\right)^{-1}\left(1+\frac1p\right)^{-1}
       =\left(1-\frac1{p^2}\right)^{-1}.
\]
Thus \(L(1,\chi_d)\) and \(\zeta(2)/L(1,\chi_d)\) have the same two
extreme local factors. For \(p\mid d\) their local factors are \(1\)
and \((1-p^{-2})^{-1}\), respectively.

For comparison take independent random variables \(X(p)\), indexed
by the primes, with
\[
 \Prob(X(p)=1)=\Prob(X(p)=-1)=\frac{p}{2(p+1)},\qquad
 \Prob(X(p)=0)=\frac1{p+1}.
\]
The product \(L(1,X)=\prod_p(1-X(p)/p)^{-1}\) converges almost surely.
The corresponding tail probabilities are
\[
 \Phi(\tau)=\Prob\big(L(1,X)>e^\gamma\tau\big),\qquad
 \Psi(\tau)=\Prob\left(L(1,X)<\frac{\zeta(2)}{e^\gamma\tau}\right).
\]
Throughout, \(\log_j\) denotes the \(j\)-fold iterated natural logarithm.
GRH refers to the generalized Riemann hypothesis for Dirichlet
\(L\)-functions.

\subsection{Main results}
\begin{theorem}[Relative error]\label{rel}
Let \(x\) be sufficiently large. In the respective ranges
\begin{equation}\label{range}
\begin{aligned}
 0<\tau&\le\log_2 x+\log_4 x-12 &&\text{unconditionally},\\
 0<\tau&\le\log_2 x+\log_3 x-12 &&\text{under GRH},
\end{aligned}
\end{equation}
we have uniformly
\begin{equation}\label{ratio}
 \left|\frac{\Phi_x(\tau)}{\Phi(\tau)}-1\right|
 +\left|\frac{\Psi_x(\tau)}{\Psi(\tau)}-1\right|
 \ll
 \begin{cases}
  \dfrac{e^\tau}{\log x\log_3 x}&\text{unconditionally},\\[5pt]
  \dfrac{e^\tau}{\log x\log_2 x}&\text{under GRH}.
 \end{cases}
\end{equation}
Throughout these ranges,
\[
 \frac12\le\frac{\Phi_x(\tau)}{\Phi(\tau)}\le2,\qquad
 \frac12\le\frac{\Psi_x(\tau)}{\Psi(\tau)}\le2.
\]
\end{theorem}
In particular, \(\Phi_x(\tau)\sim\Phi(\tau)\) and
\(\Psi_x(\tau)\sim\Psi(\tau)\) uniformly if \(12\) in \eqref{range} is
replaced by any \(w(x)\to\infty\). At the stated endpoints the right
side of \eqref{ratio} has size \(e^{-12}\), so the error bound alone
does not imply either equivalence. Proposition~\ref{edge} gives explicit
bounds there.

For \(j\ge1\) define
\begin{equation}\label{constants}
 C_j=\int_0^1\frac{\tanh v}{v}(\log v)^{j-1}\dd v
    +\int_1^\infty\frac{\tanh v-1}{v}(\log v)^{j-1}\dd v .
\end{equation}
In particular \(C_1=\gamma+\log(4/\pi)=0.81878014\ldots\).

\begin{theorem}[Logarithmic expansion]\label{logresult}
For each fixed integer \(J\ge0\), uniformly for \(\tau\ge1\) in
\eqref{range}, we have
\begin{equation}\label{expansion}
\begin{aligned}
 \log\Phi_x(\tau)&=-\frac{e^{\tau-C_1}}{\tau}
 \left(1+\sum_{j=1}^J\frac{\beta_j}{\tau^j}
       +O_J\left(\frac1{\tau^{J+1}}\right)\right),\\
 \log\Psi_x(\tau)&=-\frac{e^{\tau-C_1}}{\tau}
 \left(1+\sum_{j=1}^J\frac{\beta_j}{\tau^j}
       +O_J\left(\frac1{\tau^{J+1}}\right)\right).
\end{aligned}
\end{equation}
The coefficients are the same for both tails, with
\begin{equation}\label{beta}
 \beta_1=1-C_2-\tfrac12 C_1^2
       =1+\frac12\int_0^\infty\frac{(\log v+C_1)^2}{\cosh^2 v}\dd v
       =1.6594744197\ldots .
\end{equation}
\end{theorem}
The coefficients coincide with those in Wu's expansion for the upper
model tail \cite{Wu}. Sections~\ref{arithmetic}--\ref{real}
give a direct arithmetic proof using only real moments. This proof is
independent of Theorem~\ref{rel} and of the random model.
For example, taking \(J=1\) in \eqref{expansion} gives
\[
 \log\Phi_x(\tau)=-\frac{e^{\tau-C_1}}\tau
 -\left(1-C_2-\frac{C_1^2}{2}\right)\frac{e^{\tau-C_1}}{\tau^2}
 +O\left(\frac{e^\tau}{\tau^3}\right),
\]
and the same formula holds for \(\log\Psi_x(\tau)\). An error of this
size in the logarithm can still give a large relative error in the count.

\begin{theorem}[Asymmetry of the two tails]\label{diff}
Let \(G_{\rm Cat}=\sum_{n\ge0}(-1)^n/(2n+1)^2\) be Catalan's constant.
As \(\tau\to\infty\),
\begin{equation}\label{diffmodel}
 \frac{\Psi(\tau)}{\Phi(\tau)}-1
       \sim \frac{2G_{\rm Cat}\,e^{C_1-\tau}}{\tau}.
\end{equation}
If \(\tau\to\infty\) as \(x\to\infty\), then
\begin{equation}\label{diffarith}
 \frac{\Psi_x(\tau)}{\Phi_x(\tau)}-1
       \sim\frac{2G_{\rm Cat}\,e^{C_1-\tau}}{\tau}
 \quad\text{if}\quad
 \begin{cases}
 \tau e^{2\tau}=o(\log x\log_3 x)&\text{unconditionally},\\
 \tau e^{2\tau}=o(\log x\log_2 x)&\text{under GRH}.
 \end{cases}
\end{equation}
\end{theorem}
Coupling the two products gives \(\Psi(\tau)\ge\Phi(\tau)\). Only primes for which \(X(p)=0\) contribute to the difference.
The main contribution comes from \(p\) of size \(e^{\tau-C_1}\).
For \eqref{ratio} to detect it in the arithmetic family it suffices
that the relative errors be \(o(e^{-\tau}/\tau)\). This explains the shorter
range in \eqref{diffarith}. For example,
\(\tau=\tfrac12(\log_2 x-\log_3 x)\) satisfies the unconditional
condition, whereas at \(\tau=\tfrac12\log_2 x\) even the GRH condition
fails since \(\tau e^{2\tau}/(\log x\log_2 x)=1/2\).
Proposition~\ref{secondratio} gives the next term in the ratio and the
additional condition needed to detect it in the arithmetic family.
For the asymmetry of the tails in the cubic family, see Darbar,
David, Lal\'in and Lumley \cite{DDLL}.

\subsection{Comparison with previous work}
\paragraph{Relative errors.}
Granville and Soundararajan \cite[Theorem~1]{GS} obtained
\[
 \left|\frac{\Phi_x(\tau)}{\Phi(\tau)}-1\right|
 +\left|\frac{\Psi_x(\tau)}{\Psi(\tau)}-1\right|
 \ll\frac{1}{(\log x)^5}+
 \begin{cases}
 \dfrac{e^\tau(\log_2 x)^2}{\log x\log_3 x}&\text{unconditionally},\\[5pt]
 \dfrac{e^\tau\log_2 x}{\log x}&\text{under GRH},
 \end{cases}
\]
for \(0<\tau\le\log_2 x-2\log_3 x+\log_4 x-20\) unconditionally
and \(0<\tau\le\log_2 x-\log_3 x-20\) under GRH.
They bounded both ratios by \((\log x)^{O(1)}\) when the upper limits
were increased by \(\log_3 x\). Theorem~\ref{rel} saves a factor
\((\log_2 x)^2\) in the term depending on \(\tau\) and gives
\(1+O(1/\log_2 x)\) for both ratios throughout those enlarged ranges.
At \(\tau=\log_2 x\), for instance, \eqref{ratio} gives unconditionally
\[
 \left|\frac{\Phi_x(\log_2 x)}{\Phi(\log_2 x)}-1\right|
 +\left|\frac{\Psi_x(\log_2 x)}{\Psi(\log_2 x)}-1\right|
 \ll\frac{1}{\log_3 x}.
\]

Section~\ref{oldheight} separates the two factors of \(\log_2 x\).
Write \(\ell=\log_2 x\) and let \(H\) denote \(\log x\log_3 x\)
unconditionally and \(\log x\log_2 x\) under GRH. The terms depending
on \(\tau\) in the three bounds, each in its own range, are
\[
 \underbrace{\frac{e^\tau\ell^2}{H}}_{\text{\cite[Theorem~1]{GS}}}
 \quad\longrightarrow\quad
 \underbrace{\frac{e^\tau\ell}{H}}_{\text{Section~\ref{oldheight}}}
 \quad\longrightarrow\quad
 \underbrace{\frac{e^\tau}{H}}_{\text{Theorem~\ref{rel}}}.
\]
The first saving comes from a different inversion of the complex
moments in \cite[Theorem~3]{GS}. The second comes from the larger
disc of moments in Proposition~\ref{moments}.

\paragraph{Logarithmic expansions.}
Wu \cite{Wu} determined the upper model tail to every fixed order.
In our normalization the expansion reads
\[
 -\tau e^{C_1-\tau}\log\Phi(\tau)
 =1+\sum_{j=1}^J\frac{\beta_j}{\tau^j}+O_J(\tau^{-J-1}).
\]
We recover these coefficients independently in
Sections~\ref{saddle} and~\ref{densitysec}. To see why the same
coefficients occur on both sides, let \(k\sim e^{\tau-C_1}\) be the
common saddle of \cite[Theorem~3.1]{GS} with \(y=\infty\). Dividing
the two estimates there gives
\[
 \frac{\Psi(\tau)}{\Phi(\tau)}
 =\frac{\zeta(2)^k\,\EE L(1,X)^{-k}}{\EE L(1,X)^k}
 \left(1+O\left(\frac{(\log k)^2}{k^{1/4}}\right)\right).
\]
By the local estimate \eqref{switchbound} below, the logarithm of the
moment quotient lies between \(0\) and
\(O(k\sum_{n\ge2}n^{-3}e^{-ck/n})=O(1/k)\).
Thus \(\log\Psi-\log\Phi=O(\tau^2e^{-\tau/4})\). This transfers
every fixed coefficient of the logarithmic expansion, but leaves
the term in \eqref{diffmodel} undetermined.

The comparison in \cite[Theorem~1]{GS} already transfers these
expansions to both arithmetic tails in the enlarged ranges described
above. Indeed, for \(1\le\tau\le(\log_2 x)/2\) the two log ratios
are \(o(1)\). For larger \(\tau\) in those ranges, their absolute
values are \(O(\log_2 x)=o_J(e^\tau/\tau^{J+2})\).
Theorem~\ref{logresult} extends the expansions to \eqref{range}.

For \(e\le A\le\log_2 x\), Theorem~4 of \cite{GS} gives a relative
error \(O(1/A+1/\tau)\) in the leading term of each logarithm, up to
\[
 \tau\le
 \begin{cases}
 \log_2 x+\log_4 x-\log_2 A-20&\text{unconditionally},\\
 \log_2 x+\log_3 x-\log_2 A-20&\text{under GRH}.
 \end{cases}
\]
Choosing \(A=\log_2 x\) gives an error \(O(1/\tau)\) at the cost
of \(\log_4 x\) in the upper limit. The case \(J=0\) of
Theorem~\ref{logresult} gives this precision throughout \eqref{range}.
For fixed \(c\ge12\) it yields unconditionally
\begin{align*}
 \log\Phi_x(\log_2 x+\log_4 x-c)
 &\sim\log\Psi_x(\log_2 x+\log_4 x-c)\\
 &\sim -e^{-c-C_1}\frac{\log x\log_3 x}{\log_2 x}.
\end{align*}
Under GRH we obtain
\[
 \Phi_x(\log_2 x+\log_3 x-c)=x^{-e^{-c-C_1}+o(1)},\qquad
 \Psi_x(\log_2 x+\log_3 x-c)=x^{-e^{-c-C_1}+o(1)}.
\]
\paragraph{Large values and discrepancy.}
Under GRH, Darbar and Maiti \cite[Theorem~3 of the preprint]{DM}
give a lower bound for the proportion of fundamental discriminants
with large \(L(1,\chi_d)\) at thresholds closer to the predicted extreme.
Lamzouri \cite[Theorem~1.1, \(g=2\)]{Lam} proves unconditionally
that some fundamental discriminant \(x/4\le |d|\le x\) satisfies
\[
 L(1,\chi_d)\ge e^\gamma
 \big(\log_2 x+\log_3 x-\log(2\log 2)+o(1)\big).
\]
For characters to a fixed prime modulus see Dong, Wang and Zhang
\cite{DWZ}. Peng and Xiao \cite{PX} study discrepancy for quadratic
\(L\)-functions in the critical strip. At \(s=1\), the following
uniform estimate follows from Theorem~\ref{rel}.

\begin{corollary}\label{abs}
The full distributions satisfy
\[
 \sup_{\tau>0}\bigl(|\Phi_x(\tau)-\Phi(\tau)|
                    +|\Psi_x(\tau)-\Psi(\tau)|\bigr)
 \ll\begin{cases}
 \dfrac1{\log x\log_3 x}&\text{unconditionally},\\[4pt]
 \dfrac1{\log x\log_2 x}&\text{under GRH}.
 \end{cases}
\]
\end{corollary}
\begin{proof}
In \eqref{range} combine \eqref{ratio} with
\(\sup_{\tau>0}e^\tau(\Phi(\tau)+\Psi(\tau))<\infty\), which follows from
\cite[Proposition~1]{GS}. Beyond the respective endpoints all four tails
are bounded by their endpoint values. These are \(o((\log x)^{-2})\)
by Theorems~\ref{rel} and~\ref{logresult}.
\end{proof}

\subsection{Plan of the proof}
We keep the small prime factors exactly. On the remaining primes the
Taylor expansion is truncated by giving degree \(\nu_j\) on
\(Pe^j<p\le Pe^{j+1}\) the weight \((j+1)\nu_j\). The condition
\[
 \sum_{j\ge0}(j+1)\nu_j\le\frac{P}{\log_2 x}
\]
controls both the sum of the absolute coefficients and the remainder.
Here \(P\) is the prime cutoff in \eqref{parameters}. The resulting
moment estimate holds for
\[
 |z|\le
 \begin{cases}
 (\log x\log_3 x)/50000&\text{unconditionally},\\
 (\log x\log_2 x)/50000&\text{under GRH}.
 \end{cases}
\]
Compared with \cite[Theorem~3]{GS}, we allow a larger exceptional
set and a moment error of order \((\log x)^{-8}\) in place of
\((\log x)^{-9}\), measured against the real moment.
Lemma~\ref{bad} controls the omitted terms with a positive weight.

For Theorem~\ref{logresult} we compare the three exponents
\[
 r,\qquad r+4\sqrt{r\log r},\qquad r+8\sqrt{r\log r},
 \qquad r\sim e^{\tau-C_1}.
\]
This argument follows the method of Granville and Soundararajan
\cite[\S5]{GSz} and Dong \cite[\S5]{Dong} for \(|\zeta(1+it)|\).
Granville and Lamzouri \cite[\S\S3.3 and 6]{GL} use a related
localization of moments and discuss the quadratic family after
their formula (3.6). Appendix~\ref{shortversion} gives a short proof of the original
Theorem~4 of \cite{GS} from their arithmetic estimates.

For Theorem~\ref{rel}, exponential tilting reduces the comparison to
one-sided approximation of \(e^{-rv}\one_{\{v>0\}}\). The majorant and
minorant of Graham and Vaaler \cite{GV}, in the form given by Carneiro
and Littmann \cite{CL}, differ by a function of integral \(2\pi/T\)
at angular frequency \(T\). We obtain a relative error \(O(r/T)\)
and explicit two-sided bounds at the endpoints. Mine
\cite[\S5, (5.12)--(5.15)]{Mine} obtained an error of this order for
cusp forms using a tilted distribution and Esseen's inequality.

\section{A common arithmetic moment estimate}\label{arithmetic}
The two prime cutoffs in the proof are
\begin{equation}\label{parameters}
 y=(\log x)^{180},\qquad
 P=\begin{cases}
     (\log x)(\log_3 x)/50 &\text{unconditionally},\\
     (\log x)(\log_2 x)/50 &\text{under GRH}.
   \end{cases}
\end{equation}
Thus \(\log P\sim\log_2 x\) and
\[
 \frac{P}{(\log_2 x)^2}\longrightarrow\infty,\qquad
 \frac{P}{\log_2 x}\le\frac{\log x}{50}.
\]
For each prime \(p\) set
\[
 a_p=\frac12\log\frac{p+1}{p-1},\qquad
 b_p=-\frac12\log(1-p^{-2}),\qquad c_p=a_p+b_p=-\log(1-1/p).
\]
Define
\begin{equation}\label{M}
 \M(z)=\prod_p M_p(z),\qquad
 M_p(z)=\frac{1+\frac p2(1-1/p)^{-z}+\frac p2(1+1/p)^{-z}}{p+1}
       =\frac{1+p e^{zb_p}\cosh(za_p)}{p+1}.
\end{equation}
Write \(\M_v(z)=\prod_{p\le v}M_p(z)\). Since \(M_p(z)=1+O(p^{-2})\)
uniformly on compact sets, \(\M\) is entire. For real \(r\) we have
\(\M(r)>0\). We derive the product in \eqref{M} by retaining squares.

\begin{proposition}\label{moments}
For all sufficiently large \(x\) there is a set \(\G\subseteq\D(x)\)
independent of \(z\), with
\[
 \frac{|\D(x)\setminus\G|}{|\D(x)|}
 \le\exp\left(-\frac{2P}{\log_2 x}\right),
\]
such that, uniformly for \(|z|\le P/1000\),
\begin{equation}\label{mom}
 \frac1{|\D(x)|}\sum_{d\in\G} L(1,\chi_d)^z
   =\M(z)+O\left(\frac{\M(\Re z)}{(\log x)^8}\right).
\end{equation}
\end{proposition}
All complex powers of positive numbers use the real logarithm.
The error in \eqref{mom} is measured by a real moment, even when the
complex main term is small.

\subsection{The contribution of the squares}
Let \(w(n)\) be formal multiplicative monomials with \(w(m)w(n)=w(mn)\).
For a polynomial \(Q=\sum_n c_n w(n)\), define
\[
 \diag Q=\sum_{n=\square} c_n\prod_{p\mid n}\frac{p}{p+1},
 \qquad \norm Q_1=\sum_n |c_n|,\qquad Q(d)=\sum_n c_n\chi_d(n).
\]
These definitions extend to absolutely summable series.
The functional \(\diag\) is multiplicative on expressions supported on
disjoint sets of primes. At a single prime,
\begin{equation}\label{local}
 \diag f(w(p))=\frac{f(0)+p(f(1)+f(-1))/2}{p+1}.
\end{equation}
Replacing \(w(p)^j\) by \(w(p)\) for odd \(j\), and by \(w(p)^2\)
for positive even \(j\), preserves \(Q(d)\) and \(\diag Q\). The norm
of the resulting polynomial can only decrease.

\begin{lemma}\label{transfer}
Suppose every monomial in \(Q\) satisfies
\[
 p\mid n\ \Longrightarrow\ p\le y,\qquad
 \log n\le25P,\qquad \omega(n)\le\frac{12P}{\log_2 x},
\]
where \(\omega(n)\) counts the distinct prime factors of \(n\).
Then
\[
 \left|\frac1{|\D(x)|}\sum_{d\in\D(x)}Q(d)-\diag Q\right|
 \le\exp\left(-\frac{10P}{\log_2 x}\right)\norm Q_1 .
\]
\end{lemma}
\begin{proof}
It suffices to treat one monomial. For \(n\) a square, the squarefree
count in \cite[p.~1017]{GS}, applied to the radical of \(n\), gives
\[
 \frac1{|\D(x)|}\sum_{d\in\D(x)}\chi_d(n)
 =\prod_{p\mid n}\frac{p}{p+1}+O(x^{-1/2}2^{\omega(n)}).
\]
The error suffices since
\[
 x^{-1/2}2^{\omega(n)}
 \le \exp\left\{(-25+12\log 2)\frac{P}{\log_2 x}\right\}.
\]
Deleting \(d=1\) changes each normalized character sum by \(O(1/x)\).

For a nonsquare write \(n=n_0 b^2\) with \(n_0>1\) squarefree.
Unconditionally choose \(k=\lfloor\log_3 x\rfloor\). The estimate
of Graham and Ringrose \cite{GR} in the form of
\cite[Lemma~4.2]{GS} gives
\begin{align*}
 \left|\frac1{|\D(x)|}\sum_{d\in\D(x)}\chi_d(n)\right|
 &\ll x^{-k/(8\cdot2^k)}(2y)^{1/3}n_0^{1/(7\cdot2^k)}
       d(n_0)^{k^2/2^k} \\
 &\qquad{}\times\prod_{p\mid n}(1+p^{-1+k/(8\cdot2^k)})+x^{-1},
\end{align*}
where \(d(n_0)\) counts divisors. We detail the uniformity in \(k\). After removing square divisors
as in \cite[Lemma~4.2]{GS}, the inner characters are induced by
nonprincipal primitive characters of conductor \(q\mid4n_0\).
The odd part of \(n_0\) divides \(q\). If \(n_0=2\), both twists
modulo \(4\) have conductor \(8\). A restriction to odd arguments
costs at most two complete or incomplete sums.

In \cite[Theorem~3.1]{Gold} the implied constant is absolute.
Taking the cutoff \(3\) in the notation of that theorem gives
\(q'\le8\). The largest prime factor of \(q\) is at most \(y\), and
\(\log q\le\log4+\sum_{p\le y}\log p\ll y\).
For \(k\ge2\), the sum of the exponents of these two quantities
and the individual exponents of \(q\) and \(d(q)\) satisfy, respectively,
\[
 \frac{k^2+7k+16}{32\cdot2^k-8}\le\frac13,\qquad
 \frac1{8\cdot2^k-2}\le\frac1{7\cdot2^k},\qquad
 \frac{3k^2+11k+8}{16\cdot2^k-4}\le\frac{k^2}{2^k}.
\]
We may weaken the saving in the length from
\((k+3)/(8\cdot2^k-2)\) to \(k/(8\cdot2^k)\). Summing over square
divisors costs \(\sum_{a\ge1}a^{-2+k/(4\cdot2^k)}\ll1\), and
inclusion--exclusion for coprimality gives the displayed product
over \(p\mid n\).

The logarithm of the first term in the character sum bound is at most
\begin{align*}
 &-\frac{k\log x}{8\cdot2^k}+\frac{\log n_0}{7\cdot2^k}
 +O\left(\log y+\omega(n)+\frac{k^2\omega(n)}{2^k}\right)\\
 &\qquad\le-\left(\frac18-\frac1{14}+o(1)\right)
              \frac{(\log x)(\log_3 x)}{2^k}.
\end{align*}
Indeed, \(k\log x\sim50P\), \(2^k\asymp(\log_2 x)^{\log 2}=o(\log_2 x)\)
and \(k^2=o(\log_2 x)\). Thus the last bound is less than
\(-11P/\log_2 x\) for large \(x\).
Under GRH, \cite[Lemma~4.5]{GS} with \(\eps=1/100\) gives
\[
 \left|\frac1{|\D(x)|}\sum_{d\in\D(x)}\chi_d(n)\right|
 \ll x^{-0.24}\exp\big(\sqrt{\log n}\big)
 \le x^{-0.24+o(1)}=o\left(e^{-10P/\log_2 x}\right),
\]
since \(\log n\le (\log x)(\log_2 x)/2\).
\end{proof}

\subsection{A weighted bound for the exceptional set}
Write \(g_p=a_p w(p)+b_p w(p)^2\). For \(w(p)=0,\pm1\),
\(g_p=-\log(1-w(p)/p)\). Denote by \(A_z\) the reduced polynomial for
\(\exp(z\sum_{p\le P}g_p)\). Its factor at \(p\le P\) is
\[
 1+ e^{zb_p}\sinh(za_p)w(p)
   +\big(e^{zb_p}\cosh(za_p)-1\big)w(p)^2.
\]
In particular
\[
 A_z(d)=\prod_{p\le P}(1-\chi_d(p)/p)^{-z},\qquad
 \diag A_z=\M_P(z).
\]
For real \(r\) put \(W_r=A_r/\M_P(r)\), so \(W_r(d)>0\) and
\(\diag W_r=1\). If \(r=\Re z\), the norm of the local factor is at most
\[
 4\max\big\{(1-1/p)^{-r},(1+1/p)^{-r}\big\}\le12M_p(r).
\]
Since \(\pi(P)\sim P/\log_2 x\) and \(\log 12<2.6\), we obtain
\begin{equation}\label{weightnorm}
 \begin{aligned}
 \max\left\{\frac{\norm{A_z}_1}{\M_P(r)},\norm{W_r}_1\right\}
     &\le 12^{\pi(P)}\le e^{2.6P/\log_2 x},\\
 \frac1{|\D(x)|}\sum_{d\in\D(x)} W_r(d)
     &=1+O\left(e^{-7P/\log_2 x}\right).
 \end{aligned}
\end{equation}
The last line follows from Lemma~\ref{transfer} since
\(\log n\le2\sum_{p\le P}\log p=(2+o(1))P\) on the support of \(A_z\).

For integers \(0\le j\le\log(y/P)\) put
\[
 I_j=(Pe^j,Pe^{j+1}]\cap(P,y],\qquad
 U_j=\sum_{p\in I_j}g_p,\qquad
 h_j=\left\lceil\frac{5P}{(j+1)\log_2 x}\right\rceil .
\]
The prime number theorem and partial summation give, uniformly in \(j\),
\begin{equation}\label{normU}
 \norm{U_j}_1\le\frac{2}{\log_2 x},\qquad
 \max\left\{\sum_{p\in I_j}a_p^2,\sum_{p\in I_j}b_p\right\}
       \le\frac{2e^{-j}}{P\log_2 x}.
\end{equation}
Indeed \(\sum_{p>v}p^{-2}\sim1/(v\log v)\) and
\(\sum_{v<p\le ev}p^{-1}\sim1/\log v\).

\begin{lemma}\label{bad}
Write \(L(1,\chi_d;v)=\prod_{p\le v}(1-\chi_d(p)/p)^{-1}\).
There is a single set \(\G\subseteq\D(x)\) on which
\begin{align*}
 |U_j(d)|&=\left|\sum_{p\in I_j}\log(1-\chi_d(p)/p)\right|
        \le\frac{9e^{-j/4}}{\log_2 x}\qquad(0\le j\le\log(y/P)),\\
 L(1,\chi_d)&=L(1,\chi_d;y)\big(1+O((\log x)^{-10})\big).
\end{align*}
For every real \(r\),
\begin{equation}\label{weighted}
 \frac1{|\D(x)|}\sum_{d\in\D(x)\setminus\G}W_r(d)\le e^{-2P/\log_2 x}.
\end{equation}
\end{lemma}
\begin{proof}
In expanding \(U_j^{2h}\) all coefficients are nonnegative. A square
requires the linear occurrences of each prime to come in pairs. When
there are \(2i\) linear occurrences, there are \((2i)!/(2^ii!)\)
possible pairings. Discarding the factors \(p/(p+1)\) in the square
sum and using \eqref{normU}, we obtain
\begin{align*}
 \diag(U_j^{2h})
 &\le\sum_{i=0}^h\binom{2h}{2i}
       \frac{(2i)!}{2^ii!}
       \left(\sum_{p\in I_j}a_p^2\right)^i
       \left(\sum_{p\in I_j}b_p\right)^{2h-2i}\\
 &\le\left(\sqrt{\frac{4he^{-j}}{P\log_2 x}}
                      +\frac{2e^{-j}}{P\log_2 x}\right)^{2h}
 \le\left(\frac{8he^{-j}}{P\log_2 x}\right)^h .
\end{align*}
The last inequality holds for all \(h\ge1\) and large \(x\).
Since \(h_j=(5+o(1))P/((j+1)\log_2 x)\) uniformly in \(j\), we have
\begin{align*}
 \diag\left(\left(\frac{U_j\log_2 x}{9e^{-j/4}}\right)^{2h_j}\right)
 &\le\left(\frac{(40+o(1))e^{-j/2}}{81(j+1)}\right)^{h_j}\\
 &\le e^{-(j+1)h_j/2}\le e^{-2.5P/\log_2 x}.
\end{align*}
Every monomial of \(W_r U_j^{2h_j}\) satisfies
\begin{align*}
 \omega(n)&\le\pi(P)+2h_j\le 12P/\log_2 x,\\
 \log n&\le2\sum_{p\le P}\log p+4h_j(\log P+j+1)
                 \le(22+o(1))P<25P .
\end{align*}
By \eqref{weightnorm} and \eqref{normU},
\[
 \left\|W_r\left(\frac{U_j\log_2 x}{9e^{-j/4}}\right)^{2h_j}\right\|_1
 \le e^{2.6P/\log_2 x}(2e^{j/4}/9)^{2h_j}\le e^{5.2P/\log_2 x}.
\]
The prime supports of \(W_r\) and \(U_j\) are disjoint, so
\(\diag W_r=1\) and Lemma~\ref{transfer} give
\begin{align*}
 \frac1{|\D(x)|}\sum_{\substack{d\in\D(x)\\
                    |U_j(d)|>9e^{-j/4}/\log_2 x}} W_r(d)
 &\le\frac1{|\D(x)|}\sum_{d\in\D(x)}W_r(d)
         \left(\frac{U_j(d)\log_2 x}{9e^{-j/4}}\right)^{2h_j}\\
 &\le e^{-2.5P/\log_2 x}+e^{-4.8P/\log_2 x}.
\end{align*}

By \cite[Proposition~2.2, (2.1)]{GS} with \(Q=x\) and \(A=4\), the
short Euler product formula fails for at most \(x^{1/2}\) discriminants.
Indeed its relative error is
\[
 \ll \frac{(1+\log^2 y)\log x}{y^{1/16}}
 \ll\frac{(\log_2 x)^2}{(\log x)^{41/4}}\ll\frac1{(\log x)^{10}}.
\]
Remove these exceptions together with the sets
\(\{|U_j(d)|>9e^{-j/4}/\log_2 x\}\). Since \(W_r(d)\le\norm{W_r}_1\)
and there are \(O(\log_2 x)\) intervals, we obtain
\[
 \frac1{|\D(x)|}\sum_{d\in\D(x)\setminus\G}W_r(d)
 \ll x^{-1/2}e^{2.6P/\log_2 x}+(\log_2 x)e^{-2.5P/\log_2 x}
 =o(e^{-2P/\log_2 x}).
\]
Taking \(r=0\) yields the unweighted assertion of Proposition~\ref{moments}.
\end{proof}

\subsection{Truncation by weighted degree}
Throughout this subsection sums and products over \(j\) run over the
integers \(0\le j\le\log(y/P)\). We approximate
\(\exp(z\sum_j U_j)\) by
\begin{equation}\label{poly}
 Q_z=\sum_{\substack{\nu_j\ge0\ \text{for all }j\\
                 \sum_j(j+1)\nu_j\le P/\log_2 x}}
           \prod_j\frac{(zU_j)^{\nu_j}}{\nu_j!}.
\end{equation}
The norm bound \(\norm{U_j}_1\le2/\log_2 x\) is uniform in \(j\),
whereas on \(\G\) we have \(|U_j(d)|\le9e^{-j/4}/\log_2 x\).
The weight \(j+1\) in \eqref{poly} exploits both estimates.

\begin{lemma}\label{polyest}
Uniformly for \(|z|\le P/1000\),
\begin{align}
 \norm{Q_z}_1&\le e^{1.01P/\log_2 x},\label{lone}\\
 \sup_{d\in\G}\left|\exp\left(z\sum_j U_j(d)\right)-Q_z(d)\right|
     &\le e^{-0.03P/\log_2 x},\label{point}\\
 \left|\diag\left(\exp\left(z\sum_j U_j\right)-Q_z\right)\right|
     &\le e^{-P/(10\log_2 x)}.\label{diagtail}
\end{align}
\end{lemma}
\begin{proof}
For a retained term insert the factor
\(\exp(P/\log_2 x-\sum_j(j+1)\nu_j)\ge1\). The full series gives
\begin{align*}
 \norm{Q_z}_1
 &\le\exp\left(\frac{P}{\log_2 x}+|z|\sum_j e^{-j-1}\norm{U_j}_1\right)\\
 &\le\exp\left\{\left(1+\frac{2}{1000(e-1)}\right)
                       \frac{P}{\log_2 x}\right\}.
\end{align*}
For an omitted term insert
\(\exp((\sum_j(j+1)\nu_j-P/\log_2 x)/8)\ge1\). On \(\G\) this gives
\begin{align*}
 \left|\exp\left(z\sum_j U_j(d)\right)-Q_z(d)\right|
 &\le\exp\left(-\frac{P}{8\log_2 x}
    +|z|\sum_j e^{(j+1)/8}\frac{9e^{-j/4}}{\log_2 x}\right)\\
 &\le\exp\left\{\left(-\frac18+\frac{0.009e^{1/8}}{1-e^{-1/8}}\right)
                    \frac{P}{\log_2 x}\right\}.
\end{align*}
This proves \eqref{point}.

For \eqref{diagtail}, insert the same factor before extracting squares.
Since the \(U_j\) have nonnegative coefficients, we can replace \(z\)
by \(|z|\) in an upper bound. By \eqref{local}, for \(s\ge0\),
\[
 \diag(e^{s g_p})=M_p(s)\le e^{s b_p+s^2a_p^2/2}.
\]
Multiplicativity on disjoint prime supports and \eqref{normU} yield
\begin{align*}
 &\left|\diag\left(\exp\left(z\sum_j U_j\right)-Q_z\right)\right|\\
 &\quad\le e^{-P/(8\log_2 x)}
      \prod_j\diag\left(\exp\left(|z|e^{(j+1)/8}U_j\right)\right)\\
 &\quad\le\exp\left\{-\frac{P}{8\log_2 x}
   +\sum_j\left(2|z|e^{(j+1)/8}+|z|^2e^{(j+1)/4}\right)
                       \frac{e^{-j}}{P\log_2 x}\right\}.
\end{align*}
The linear sum is \(O(1/\log_2 x)\), and the quadratic sum is at most
\(10^{-6}e^{1/4}P/((1-e^{-3/4})\log_2 x)\). This proves the lemma.
\end{proof}

\begin{proof}[Proof of Proposition~\ref{moments}]
Write \(r=\Re z\). On the support of \(A_zQ_z\), we have
\begin{align*}
 \omega(n)&\le\pi(P)+P/\log_2 x,\\
 \log n&\le2\sum_{p\le P}\log p+2\sum_j\nu_j(\log P+j+1)
                    \le(4+o(1))P.
\end{align*}
By Lemma~\ref{transfer}, \eqref{weightnorm} and \eqref{lone},
\[
 \frac1{|\D(x)|}\sum_{d\in\D(x)} A_z(d)Q_z(d)
   =\M_P(z)\diag Q_z+O\left(e^{-6P/\log_2 x}\M_P(r)\right).
\]
Since \(|A_z(d)|=A_r(d)=\M_P(r)W_r(d)\), equation \eqref{weighted} gives
\[
 \frac1{|\D(x)|}\sum_{d\in\D(x)\setminus\G}|A_z(d)Q_z(d)|
 \le e^{(1.01-2)P/\log_2 x}\M_P(r).
\]
In fact, the unweighted case \(r=0\) of \eqref{weighted} would suffice
here. In \eqref{local} the coefficient of each extreme local value is
\(p/(2(p+1))\), so
\[
 \sup_{d\in\D(x)}W_r(d)
 \le\prod_{p\le P}\frac{2(p+1)}p
 =\exp\left((\log 2+o(1))\frac{P}{\log_2 x}\right).
\]
Together with \eqref{lone}, this gives the exponent
\(1.01+\log 2-2+o(1)<-0.29\) in place of \(1.01-2\), which
still suffices for the error below.
On \(\G\) the cost of \eqref{point} is at most
\[
 e^{-0.03P/\log_2 x}\frac1{|\D(x)|}\sum_{d\in\D(x)} A_r(d)
 \ll e^{-0.03P/\log_2 x}\M_P(r).
\]
Finally \(|\M_P(z)|\le\M_P(r)\) by \eqref{local}, and
\(\M_P(z)\diag(\exp(z\sum_jU_j))=\M_y(z)\). Thus \eqref{diagtail} yields
\begin{equation}\label{trim}
 \frac1{|\D(x)|}\sum_{d\in\G}L(1,\chi_d;y)^z
     =\M_y(z)+O\left(e^{-0.03P/\log_2 x}\M_P(r)\right).
\end{equation}

For both signs of \(r\) we have \(M_p(r)\ge e^{-|r|b_p}\). Hence
\[
 \frac{\M_y(r)}{\M_P(r)}\ge
 \exp\left(-|r|\sum_{p>P} b_p\right)
 \ge\exp\left(-O\left(\frac{|r|}{P\log_2 x}\right)\right)\ge\frac12.
\]
For \(p>y\), expansion of \eqref{M} gives
\(M_p(z)=1+O((|z|+|z|^2)/p^2)\), whence
\[
 \M(z)=\M_y(z)\big(1+O((\log x)^{-170})\big).
\]
This identity holds even if \(\M_y(z)=0\).
First use \eqref{trim} at \(z=r\) to bound the restricted average of
\(L(1,\chi_d;y)^r\) by \(O(\M(r))\). Then Lemma~\ref{bad} gives
\[
 \frac1{|\D(x)|}\sum_{d\in\G}
 \left|L(1,\chi_d)^z-L(1,\chi_d;y)^z\right|
 \ll\frac{|z|\M(r)}{(\log x)^{10}}\ll\frac{\M(r)}{(\log x)^8}.
\]
Since \(|\M_y(z)|\le\M_y(r)\), the proof is complete.
\end{proof}

\section{The saddle point of the arithmetic product}\label{saddle}
We use the two logarithms
\[
 V_{+,d}=\log L(1,\chi_d),\qquad
 V_{-,d}=\log\frac{\zeta(2)}{L(1,\chi_d)} .
\]
We write \(+\) and \(-\) for the signs \(\epsilon=+1,-1\) in subscripts.
Both counts now have the same threshold,
\begin{equation}\label{twosigns}
 \frac{\#\{d\in\D(x):V_{\epsilon,d}>\gamma+\log\tau\}}{|\D(x)|}
 =\begin{cases}
 \Phi_x(\tau)&(\epsilon=+1),\\
 \Psi_x(\tau)&(\epsilon=-1).
 \end{cases}
\end{equation}
The logarithms of the two moment products in Proposition~\ref{moments} are
\[
 K_+(s)=\log\M(s),\qquad
 K_-(s)=s\log\zeta(2)+\log\M(-s).
\]
In particular, for real \(|s|\le P/1000\) we have
\begin{equation}\label{realmoment}
 \frac1{|\D(x)|}\sum_{d\in\G} e^{sV_{\epsilon,d}}
    =e^{K_\epsilon(s)}\left(1+O\left(\frac1{(\log x)^8}\right)\right).
\end{equation}
For the positive sign the summand is \(L(1,\chi_d)^s\), and for the
negative sign it is \((\zeta(2)/L(1,\chi_d))^s\).
This real estimate suffices for Theorem~\ref{logresult}.

\subsection{Derivatives of the Euler product}
With the local logarithms \(a_p,b_p,c_p\) from Section~\ref{arithmetic},
\begin{equation}\label{localmom}
 K_\epsilon(s)=\sum_p\log D_{\epsilon,p}(s),\qquad
 D_{\epsilon,p}(s)=\frac{p e^{sb_p}\cosh(sa_p)+e^{(1-\epsilon)sb_p}}{p+1}.
\end{equation}
The exponents \(b_p+a_p,b_p-a_p,(1-\epsilon)b_p\) are distinct.
Hence each logarithm in \eqref{localmom} is strictly convex with positive
second derivative, and \(K_\epsilon''(s)>0\). For the positive sign the
coefficients of \(K_+'(s)\) below are those of Wu
\cite{Wu}. We give the estimates for both signs, keeping
absolute error bounds for individual primes for use in
Section~\ref{difference}.

\begin{lemma}\label{Kexp}
As \(s\to\infty\), uniformly for either sign and for each fixed \(J\ge0\),
\begin{align}
 K_\epsilon'(s)
 &=\gamma+\log_2 s+\sum_{j=1}^{J+1}\frac{C_j}{(\log s)^j}
                    +O_J\left(\frac1{(\log s)^{J+2}}\right),\label{expder}\\
 K_\epsilon''(s)&=\frac1{s\log s}
             \left(1+O\left(\frac1{\log s}\right)\right),\label{expsecond}\\
 sK_\epsilon'(s)-K_\epsilon(s)
 &=\frac s{\log s}\left(1+O\left(\frac1{\log s}\right)\right).\label{exprate}
\end{align}
More precisely, the last estimate has the expansion
\[
 sK_\epsilon'(s)-K_\epsilon(s)
 =\frac s{\log s}\left\{1+\sum_{j=1}^J\frac{j!}{(\log s)^j}
   \left(1-\sum_{k=1}^j\frac{C_k}{(k-1)!}\right)
          +O_J\left(\frac1{(\log s)^{J+1}}\right)\right\}.
\]
\end{lemma}
\begin{proof}
The local identity
\[
 \log D_{\epsilon,p}(s)=sb_p+\log\cosh(sa_p)
   +\log\left(\frac{1+e^{-\epsilon sb_p}/(p\cosh(sa_p))}{1+1/p}\right)
\]
isolates the term arising from \(p\mid d\).
Since \(a_p-b_p=\log(1+1/p)\gg1/p\), we have for \(s\ge1\)
\[
 \frac{e^{-\epsilon sb_p}}{p\cosh(sa_p)}
 \le\frac2p \exp\left(-s\log(1+1/p)\right)\ll \frac{e^{-cs/p}}p
\]
with an absolute \(c>0\). Differentiating the last logarithm in the
local identity \(j=1,2\) times gives \(O(p^{-j-1}e^{-cs/p})\).
For the other terms \(a_p=1/p+O(p^{-3})\) gives
\begin{align*}
 a_p\big(\tanh(sa_p)-1\big)-\frac{\tanh(s/p)-1}p
    &\ll (p^{-3}+sp^{-4})e^{-cs/p},\\
 a_p^2\sech^2(sa_p)-\frac{\sech^2(s/p)}{p^2}
    &\ll (p^{-4}+sp^{-5})e^{-cs/p}.
\end{align*}
All differentiated sums converge locally uniformly. Splitting at \(s\)
and using dyadic intervals below \(s\) yields
\(\sum_{n\ge2}n^{-j-1}e^{-cs/n}\ll_j s^{-j}\) for \(j\ge1\).
Summing the absolute errors, we find
\begin{equation}\label{Gdiff}
\begin{aligned}
 K_\epsilon'(s)&=\sum_p\left(-\log(1-1/p)
                          +\frac{\tanh(s/p)-1}{p}\right)+O(1/s),\\
 K_\epsilon''(s)&=\sum_p\frac{\sech^2(s/p)}{p^2}+O(1/s^2).
\end{aligned}
\end{equation}

Separating the primes at \(s\) in the first line gives
\begin{align*}
 K_\epsilon'(s)
   &=\sum_{p\le s}\log\frac p{p-1}
      +\sum_p\frac{\tanh(s/p)-\one_{\{p\le s\}}}p+O(1/s)\\
   &=\gamma+\log_2 s+\sum_p\frac{\tanh(s/p)-\one_{\{p\le s\}}}p
                              +O_A((\log s)^{-A}).
\end{align*}
Here we used \(\sum_{p>s}(-\log(1-1/p)-1/p)\ll1/s\) and Mertens'
formula with the classical prime number theorem, for any fixed \(A>0\).
The ranges \(p\le\sqrt s\) and \(p>s^2\) in the remaining sum cost \(O(1/s)\).
Partial summation on either side of \(s\), followed by \(v=s/t\), gives
\begin{equation}\label{primeintegral}
 \sum_p\frac{\tanh(s/p)-\one_{\{p\le s\}}}p
 =\int_{1/s}^{\sqrt s}\frac{\tanh v-\one_{\{v\ge1\}}}{\log s-\log v}
                          \frac{\dd v}v+O_A((\log s)^{-A}).
\end{equation}
Indeed, on \([\sqrt s,s^2]\) the prime-counting error is
\(O_A(t/(\log s)^{A+2})\). Off the jump the derivative of
\((\tanh(s/t)-\one_{\{t\le s\}})/t\) is \(O(t^{-2})\), and the jump
itself costs \(O_A((\log s)^{-A-2})\).
In \eqref{primeintegral} use the identity
\[
 \frac{1}{\log s-\log v}=
 \sum_{j=1}^{J+1}\frac{(\log v)^{j-1}}{(\log s)^j}
 +\frac{(\log v)^{J+1}}{(\log s)^{J+1}(\log s-\log v)} .
\]
Since \(\log s-\log v\ge(\log s)/2\), the integrated remainder is
\(O_J((\log s)^{-J-2})\). The integrals of the other terms extend to
\((0,\infty)\) with an error of the same order. Equation \eqref{constants}
then gives \eqref{expder}.

For the second line of \eqref{Gdiff}, partial summation gives
\[
 \sum_p\frac{\sech^2(s/p)}{p^2}
 =\frac1s\int_{1/s}^{\sqrt s}\frac{\sech^2 v}{\log s-\log v}\dd v
     +O\left(\frac1{s(\log s)^2}\right)
 =\frac1{s\log s}+O\left(\frac1{s(\log s)^2}\right).
\]
The omitted tails are \(O(s^{-2})\). On the remaining interval the
derivative of \(t^{-2}\sech^2(s/t)\) is
\(O(t^{-3}(1+s/t)e^{-cs/t})\), and \(\int_0^\infty\sech^2 v\dd v=1\).
This proves \eqref{expsecond}.

To prove \eqref{exprate} and its expansion, integrate \eqref{expder}
from \(3\) to \(s\) and subtract the integral from \(sK_\epsilon'(s)\).
Integration by parts gives
\begin{align*}
 sK_\epsilon'(s)-K_\epsilon(s)
 &=\int_3^s\frac{\dd t}{\log t}
   -\sum_{k=1}^J k C_k\int_3^s\frac{\dd t}{(\log t)^{k+1}}
   +O_J\left(\frac{s}{(\log s)^{J+2}}\right),\\
 \int_3^s\frac{\dd t}{(\log t)^{k+1}}
 &=\frac{s}{(\log s)^{k+1}}
   +(k+1)\int_3^s\frac{\dd t}{(\log t)^{k+2}}+O_k(1).
\end{align*}
At order \(s/(\log s)^{j+1}\), the first integral contributes \(j!\).
The integral multiplied by \(-kC_k\) contributes
\(-j!C_k/(k-1)!\) for \(1\le k\le j\). Summing gives the stated formula.
\end{proof}

\subsection{Inverting the saddle equation}
For large \(\tau\) and each \(\epsilon\), let \(r=r_\epsilon(\tau)\)
be the unique solution of
\[
 K_\epsilon'(r)=\gamma+\log\tau .
\]
Strict convexity and \eqref{expder} give existence and uniqueness.
In particular,
\[
 \log\tau=\log_2 r+\frac{C_1}{\log r}+\frac{C_2}{(\log r)^2}
            +O\left(\frac1{(\log r)^3}\right).
\]
Exponentiating both sides yields
\[
 \tau=\log r+C_1+\frac{C_2+C_1^2/2}{\log r}
              +O\left(\frac1{(\log r)^2}\right).
\]
It follows first that \(\log r=\tau+O(1)\) and then that
\begin{equation}\label{rsize}
 \log r=\tau-C_1-\frac{C_2+C_1^2/2}{\tau}+O(\tau^{-2}).
\end{equation}

For higher orders substitute
\[
 \log r=\tau-C_1+\sum_{j=1}^J\frac{\alpha_j}{\tau^j}
                   +O_J(\tau^{-J-1})
\]
into the equation obtained from \eqref{expder},
\[
 \log\frac{\log r}{\tau}
       +\sum_{j=1}^{J+1}\frac{C_j}{(\log r)^j}=O_J(\tau^{-J-2}).
\]
At order \(\tau^{-j-1}\) the unknown \(\alpha_j\) has coefficient \(1\).
Successive cancellation determines all coefficients, starting with
\[
 \alpha_1=-C_2-\tfrac12 C_1^2,\qquad
 \alpha_2=-C_3-2C_1C_2-\tfrac23 C_1^3.
\]
To justify the error after truncation, the derivative of
\(K_\epsilon'(e^v)\) is \(e^vK_\epsilon''(e^v)\sim1/v\).
The residual \(O_J(\tau^{-J-2})\) for the truncated expression thus
gives \(O_J(\tau^{-J-1})\) in \(\log r\) by the mean value theorem.

The saddle equation cancels the two terms involving \(r_\epsilon'(\tau)\)
in the derivative
\[
 \frac{\mathrm d}{\mathrm d\tau}
 \bigl[r_\epsilon(\tau)(\gamma+\log\tau)
                -K_\epsilon(r_\epsilon(\tau))\bigr]
 =\frac{r_\epsilon(\tau)}{\tau}
 =\frac{e^{\tau-C_1}}\tau
   \left(\exp\left(\sum_{j=1}^J\frac{\alpha_j}{\tau^j}\right)
              +O_J(\tau^{-J-1})\right).
\]
For each fixed \(\tau_0>1\) and integer \(j\ge0\), integration by parts
gives
\[
 \int_{\tau_0}^\tau\frac{e^t}{t^{j+1}}\dd t
 =\frac{e^\tau}{\tau^{j+1}}
   +(j+1)\int_{\tau_0}^\tau\frac{e^t}{t^{j+2}}\dd t+O_{j,\tau_0}(1).
\]
Expanding the exponential and integrating from a sufficiently large
fixed \(\tau_0\), we obtain
\begin{equation}\label{asymrate}
 r(\gamma+\log\tau)-K_\epsilon(r)
 =\frac{e^{\tau-C_1}}\tau\left(1+\sum_{j=1}^J\frac{\beta_j}{\tau^j}
                         +O_J(\tau^{-J-1})\right).
\end{equation}
Indeed the integral of the remainder is \(O_J(e^\tau/\tau^{J+2})\).
Writing \([z^j]\) for coefficient extraction, the recursion is
\[
 \beta_0=1,\qquad
 \beta_j=j\beta_{j-1}+[z^j]\exp\left(\sum_{k=1}^j\alpha_k z^k\right).
\]
In particular,
\[
 \beta_1=1-C_2-\tfrac12 C_1^2,\qquad
 \beta_2=2\beta_1-C_3-2C_1C_2-\tfrac23 C_1^3
                           +\tfrac12(C_2+C_1^2/2)^2.
\]
No term in this recursion depends on the sign. For \(j\ge1\),
integration by parts on the two intervals in \eqref{constants} gives
\[
 j C_j=-\int_0^\infty(\log v)^j\sech^2 v\dd v .
\]
Taking \(j=1,2\) proves the integral identity in \eqref{beta}.
For an alternative expression for the first correction, set
\(f(v)=\log\cosh v-v\one_{\{v>1\}}\). Integrating separately on
\((0,1)\) and \((1,\infty)\), and using \(f(1^-)-f(1^+)=1\), gives
\begin{align*}
 \int_0^\infty \frac{f(v)\log v}{v^2}\dd v
  &=-1+\int_0^\infty
      \frac{(\tanh v-\one_{\{v>1\}})(1+\log v)}{v}\dd v
    = C_1+C_2-1,\\
 \beta_1&=C_1-\frac{C_1^2}{2}
       -\int_0^\infty \frac{f(v)\log v}{v^2}\dd v
     =1-C_2-\frac{C_1^2}2 .
\end{align*}
For completeness, expanding \(\sech^2 v\) into exponentials gives
\[
 \int_0^\infty v^z\sech^2 v\dd v
   =2^{1-z}\Gamma(1+z)(1-2^{1-z})\zeta(z)
\]
first for \(\Re z>1\) and then by continuation for \(\Re z>-1\).
Differentiation at \(z=0\), using \(\zeta(0)=-1/2\) and
\(\zeta'(0)=-\tfrac12\log(2\pi)\), gives \(C_1=\gamma+\log(4/\pi)\).

\Needspace{7\baselineskip}
\section{Three real moments and the counting function}\label{real}
We center each logarithm at the threshold by using the powers
\[
 e^{s(V_{\epsilon,d}-\gamma-\log\tau)}
   =\begin{cases}
   \displaystyle\left(\frac{L(1,\chi_d)}{e^\gamma\tau}\right)^s
                                            &(\epsilon=+1),\\[6pt]
   \displaystyle\left(\frac{\zeta(2)}{e^\gamma\tau L(1,\chi_d)}\right)^s
                                            &(\epsilon=-1).
   \end{cases}
\]
For either sign we seek to count the terms whose base exceeds \(1\).

\begin{lemma}\label{3mom}
As \(\tau\to\infty\) in \eqref{range}, with \(r=r_\epsilon(\tau)\),
\begin{equation}\label{direct}
 \log\frac{\#\{d\in\D(x):V_{\epsilon,d}>\gamma+\log\tau\}}{|\D(x)|}
 =K_\epsilon(r)-r(\gamma+\log\tau)+O\left(\sqrt{\frac r{\log r}}\right).
\end{equation}
\end{lemma}
\begin{proof}
Take \(h=4\sqrt{r\log r}\). By \eqref{rsize} and \eqref{parameters},
\[
 r+2h\sim e^{\tau-C_1}\le 50e^{-12-C_1}P<P/1000 .
\]
For \(0\le t\le2h\), Taylor's formula and \eqref{expsecond} imply
\[
 K_\epsilon(r+t)-K_\epsilon(r)-t(\gamma+\log\tau)
     =\frac{t^2}{2r\log r}(1+o(1)).
\]
Thus after centering, \eqref{realmoment} gives the three explicit estimates
\begin{equation}\label{threepowers}
 \frac1{|\D(x)|}\sum_{d\in\G}e^{(r+t)(V_{\epsilon,d}-\gamma-\log\tau)}
 =e^{K_\epsilon(r)-r(\gamma+\log\tau)}
 \begin{cases}
  1+o(1)&t=0,\\
  e^{8}+o(1)&t=h,\\
  e^{32}+o(1)&t=2h.
 \end{cases}
\end{equation}
Remove from the middle sum all discriminants outside
\[
 0<V_{\epsilon,d}-\gamma-\log\tau<\frac{16}{\sqrt{r\log r}}.
\]
On the left the summand is at most its value at exponent \(r\).
On the right we use
\[
 e^{-h(V_{\epsilon,d}-\gamma-\log\tau)}
       \le\exp\left(-4\sqrt{r\log r}\,\frac{16}{\sqrt{r\log r}}\right)
       =e^{-64}.
\]
Subtracting both bounds and using \eqref{threepowers}, we obtain
\begin{align*}
 &\frac1{|\D(x)|}
 \sum_{\substack{d\in\G\\0<V_{\epsilon,d}-\gamma-\log\tau<16/\sqrt{r\log r}}}
         e^{(r+h)(V_{\epsilon,d}-\gamma-\log\tau)}\\
 &\qquad\ge\left(e^8-1-e^{-64}e^{32}+o(1)\right)
                        e^{K_\epsilon(r)-r(\gamma+\log\tau)}\\
 &\qquad\ge \tfrac12 e^{8+K_\epsilon(r)-r(\gamma+\log\tau)}.
\end{align*}
Each remaining term is at most
\(\exp(16(r+h)/\sqrt{r\log r})=\exp(16\sqrt{r/\log r}+64)\).
For an upper bound, use the first line of \eqref{threepowers} and
restore the excluded discriminants. Together these give
\begin{align*}
 &\tfrac12\exp\left(K_\epsilon(r)-r(\gamma+\log\tau)
                            -16\sqrt{\frac r{\log r}}-56\right)\\
 &\qquad\le\frac{\#\{d\in\D(x):V_{\epsilon,d}>\gamma+\log\tau\}}{|\D(x)|}\\
 &\qquad\le(1+o(1))e^{K_\epsilon(r)-r(\gamma+\log\tau)}
                            +\exp\left(-\frac{2P}{\log_2 x}\right).
\end{align*}
The expression on the left of \eqref{asymrate} is increasing because
its derivative is \(r_\epsilon(\tau)/\tau>0\). Evaluating at the right
endpoint \(\log(50P)-12\) of \eqref{range} gives
\begin{equation}\label{exception}
 r(\gamma+\log\tau)-K_\epsilon(r)
 \le(1+o(1))\frac{50e^{-12-C_1}P}{\log(50P)-12}
 \le\frac{P}{\log_2 x}.
\end{equation}
The exceptional fraction is therefore negligible. Taking logarithms
gives \eqref{direct}, with either convention for equality.
\end{proof}

\begin{proof}[Proof of Theorem~\ref{logresult}]
By \eqref{twosigns}, \eqref{direct} applies to both \(\log\Phi_x(\tau)\)
and \(\log\Psi_x(\tau)\). Insert \eqref{asymrate} and use
\[
 \sqrt{\frac r{\log r}}\asymp\frac{e^{\tau/2}}{\sqrt\tau}
             =o_J\left(\frac{e^\tau}{\tau^{J+2}}\right).
\]
The lower bound at a sufficiently large fixed \(\tau_0\) and
monotonicity give a positive uniform lower bound for each frequency
on \(1\le\tau\le\tau_0\). Enlarging the implicit constant covers this
interval. The proof uses no probability model.
\end{proof}

\section{The tilted density of the random product}\label{densitysec}
We turn to relative errors. The two model variables are
\[
 V_+=\log L(1,X),\qquad V_-=\log\frac{\zeta(2)}{L(1,X)}.
\]
For a fixed sign \(\epsilon\) their prime decomposition is
\[
 V_\epsilon=\sum_p V_{\epsilon,p},\qquad
 V_{\epsilon,p}=\epsilon a_p X(p)+\epsilon b_pX(p)^2+(1-\epsilon)b_p.
\]
The local values are \(b_p+a_p,b_p-a_p,(1-\epsilon)b_p\) with probabilities
\(p/(2(p+1)),p/(2(p+1)),1/(p+1)\), respectively.
Each mean and second moment is \(O(p^{-2})\), which implies almost sure
convergence by the convergence criterion for independent sums.
For each fixed complex \(z\),
\[
 \sup_{y\ge2}\EE\left|\exp\left(z\sum_{p\le y}V_{\epsilon,p}\right)\right|^2
 =\sup_{y\ge2}\prod_{p\le y}D_{\epsilon,p}(2\Re z)<\infty
\]
by \eqref{localmom}. Uniform integrability and independence give
\[
 \EE e^{zV_\epsilon}=\prod_p D_{\epsilon,p}(z)
 =\begin{cases}
 \M(z)&(\epsilon=+1),\\
 \zeta(2)^z\M(-z)&(\epsilon=-1).
 \end{cases}
\]

Keep the sign fixed. The probability measure \(\Prob_r\) for a real
tilt \(r\) is defined on the original product space by
\[
 \mathrm d\Prob_r=e^{rV_\epsilon-K_\epsilon(r)}\dd\Prob,\qquad
 \EE_r V_\epsilon=K_\epsilon'(r),\qquad
 \operatorname{Var}_r V_\epsilon=K_\epsilon''(r).
\]
The expectation and variance identities follow by differentiation.
Write \(\mu_r\) for the law of \(V_\epsilon\) under \(\Prob_r\).
Integrating over the complement of any finite set of primes shows that
the local variables remain independent. Their masses satisfy
\[
 \Prob_r(V_{\epsilon,p}=v)
     =\frac{e^{rv}}{D_{\epsilon,p}(r)}\Prob(V_{\epsilon,p}=v).
\]

\begin{lemma}\label{density}
For \(r\ge1\), \(\mu_r\) has a continuously differentiable density \(f_r\)
with
\[
 \norm{f_r}_\infty\ll\sqrt{r\log(2r)},\qquad
 \norm{f'_r}_\infty\ll r\log(2r).
\]
Both norms are also bounded for \(r=-1\). As \(r\to\infty\),
\begin{equation}\label{localclt}
 f_r(K_\epsilon'(r))\sim \frac1{\sqrt{2\pi K_\epsilon''(r)}}
                     \sim\sqrt{\frac{r\log r}{2\pi}} .
\end{equation}
\end{lemma}
\begin{proof}
Use the convention \(\widehat\mu(t)=\int e^{itv}\dd\mu(v)\).
As in \cite[Lemma~3.2]{GS}, take \(W=\max(3,|r|,|t|)\) and use only
primes \(2W<p\le4W\). Both local masses at \(b_p\pm a_p\) are bounded
below by an absolute positive constant. Their phase difference is
\(2|t|a_p\asymp|t|/W\), at most \(2\). Expanding the squared modulus gives
\[
 \left|\EE_r e^{itV_{\epsilon,p}}\right|^2
   \le 1-2\Prob_r(V_{\epsilon,p}=b_p+a_p)\Prob_r(V_{\epsilon,p}=b_p-a_p)
                      (1-\cos(2ta_p))
   \le 1-\frac{ct^2}{W^2}.
\]
Multiplication and the prime number theorem give
\begin{equation}\label{decay}
 |\widehat\mu_r(t)|\ll\exp\left(-\frac{c't^2}{W\log W}\right).
\end{equation}
Integrating against \(1\) and \(|t|\) gives the two bounds by inversion.
The same argument at \(r=0\) shows that the original law has no atoms.

For \(r\to\infty\) the gap between \(c_p=b_p+a_p\) and each other
local value is \(\gg1/p\). Hence \(\Prob_r(V_{\epsilon,p}\ne c_p)\ll
e^{-cr/p}\). Since the local range is \(O(1/p)\), \eqref{expsecond} gives
\[
 \frac{\sum_p\EE_r|V_{\epsilon,p}-\EE_rV_{\epsilon,p}|^3}
      {K_\epsilon''(r)^{3/2}}
 \ll(r\log r)^{3/2}\sum_p\frac{e^{-cr/p}}{p^3}
 \ll \frac{(\log r)^{3/2}}{\sqrt r}=o(1).
\]
Expanding the centered local characteristic functions to second order
now gives, for each fixed \(t\),
\[
 \EE_r\exp\left(it\,\frac{V_\epsilon-K_\epsilon'(r)}
                               {\sqrt{K_\epsilon''(r)}}\right)
       \longrightarrow e^{-t^2/2}.
\]
Indeed the quadratic terms sum to \(-t^2/2\), while the absolute
remainders sum to \(o(1)\). The largest normalized local variance
tends to zero by the same third-moment bound.
For \(|t|\le r\sqrt{K_\epsilon''(r)}\), equation \eqref{decay} at
\(t/\sqrt{K_\epsilon''(r)}\) gives an integrable bound \(O(e^{-c''t^2})\).
The rest of the integral is
\[
 \ll\sqrt{K_\epsilon''(r)}
      \int_r^\infty\exp(-c'v/\log v)\dd v=o(1).
\]
Fourier inversion at the origin of the normalized density proves
\eqref{localclt}.
\end{proof}

At \(r=r_\epsilon(\tau)\) we have \(K_\epsilon'(r)=\gamma+\log\tau\).
Undoing the tilt and using the derivative bound, we obtain
\begin{equation}\label{q}
\begin{aligned}
 &e^{r(\gamma+\log\tau)-K_\epsilon(r)}
            \Prob(V_\epsilon>\gamma+\log\tau)\\
 &\qquad=\int_0^\infty e^{-rv} f_r(\gamma+\log\tau+v)\dd v\\
 &\qquad=\frac{f_r(\gamma+\log\tau)}r
           +O\left(r\log r\int_0^\infty v e^{-rv}\dd v\right)
       \sim\sqrt{\frac{\log r}{2\pi r}} .
\end{aligned}
\end{equation}
Taking logarithms in \eqref{q} and using \eqref{asymrate} gives the
model expansions, since the logarithm of the prefactor is \(O(\tau)\).
Uniqueness of the asymptotic expansion of
\(-\tau e^{C_1-\tau}\log\Phi(\tau)\) identifies its coefficients
with those of Wu \cite{Wu} in the normalization of Section~\ref{intro}.

For large \(\tau\) in \eqref{range}, equation \eqref{exception} implies
\begin{equation}\label{restored}
 \frac{\exp(-2P/\log_2 x)}{\Prob(V_\epsilon>\gamma+\log\tau)}
   \ll\sqrt{\frac{r}{\log r}}\exp\left(-\frac P{\log_2 x}\right)
   =o(1/P).
\end{equation}
Thus restoring the exceptional discriminants will have negligible
effect on either relative error.

\section{One-sided approximation and relative errors}\label{inversion}
For \(T=9P/10000\) define the finite measure
\[
 \mu_{x,r}=\frac{e^{-K_\epsilon(r)}}{|\D(x)|}
          \sum_{d\in\G} e^{r V_{\epsilon,d}}\delta_{V_{\epsilon,d}},
\]
where \(\delta_b\) denotes the unit mass at \(b\).
For \(|r|\le P/2500\) and \(|t|\le T\),
\[
 |r+it|\le\frac{\sqrt{4^2+9^2}}{10000}P<P/1000.
\]
By Proposition~\ref{moments},
\begin{equation}\label{freq}
 \sup_{|t|\le T}|\widehat\mu_{x,r}(t)-\widehat\mu_r(t)|
                 \ll\frac1{(\log x)^8}.
\end{equation}
For instance, when \(\epsilon=-1\) the difference inside the absolute
value equals
\[
 \frac{\zeta(2)^{it}}{\M(-r)}
 \left(\frac1{|\D(x)|}\sum_{d\in\G}L(1,\chi_d)^{-r-it}
                           -\M(-r-it)\right).
\]

\subsection{Approximating the truncated exponential}
For \(r,T>0\) we use the extremal functions of Graham and Vaaler
\cite{GV} in the normalization of Carneiro and Littmann
\cite[Theorem~2 and (2.1)]{CL}. These are integrable functions
\(H^-,H^+\) whose Fourier transforms are
supported on \([-T,T]\) and which satisfy
\begin{equation}\label{kernel}
\begin{aligned}
 H^-(v)&\le e^{-rv}\one_{\{v>0\}}\le H^+(v),\\
 H^+(v)-H^-(v)&=\left(\frac{\sin(Tv/2)}{Tv/2}\right)^2 .
\end{aligned}
\end{equation}
In \cite{CL} we take \(c=0\), \(\lambda=r\) and \(\delta=T/(2\pi)\).
Thus the exponential type is \(2\pi\delta=T\) in our angular
frequency convention.
The Fourier support follows from the exponential type by the
Paley--Wiener theorem. Subtracting the interpolation series gives
the second identity. Since \(H^-(0)=0,\ H^+(0)=1\), both endpoint
conventions are covered. The integrals in \cite[(2.5), (2.7)]{CL} give
\begin{equation}\label{bfunctions}
 \int_\R H^-(v)\dd v=\frac{2\pi/T}{e^{2\pi r/T}-1},\qquad
 \int_\R H^+(v)\dd v=\frac{2\pi/T}{1-e^{-2\pi r/T}} .
\end{equation}
In particular,
\[
 \int_\R|H^\pm(v)-e^{-rv}\one_{\{v>0\}}|\dd v\le\frac{2\pi}T,\qquad
 \norm{H^\pm}_{L^1}\le\frac1r+\frac{2\pi}T.
\]

For \(1\le r\le P/2500\) and any real shift \(a\), Fourier inversion
and \eqref{freq} imply
\begin{equation}\label{transferH}
\begin{aligned}
 &\left|\int_\R H^\pm(v-a)\dd(\mu_{x,r}-\mu_r)(v)\right|\\
 &\quad\le\frac1{2\pi}\int_{-T}^T|\widehat H^\pm(t)|
            |\widehat\mu_{x,r}(-t)-\widehat\mu_r(-t)|\dd t\\
 &\quad\ll\frac{1+T/r}{(\log x)^8}=o(1/T),
\end{aligned}
\end{equation}
since \(T\ll\log x\log_2 x\). Using \eqref{kernel} on either side gives
\begin{equation}\label{qgap}
\begin{aligned}
 &\left|\int_{(a,\infty)} e^{-r(v-a)}\dd(\mu_{x,r}-\mu_r)(v)\right|\\
 &\qquad\le \frac{2\pi}T\norm{f_r}_\infty+o(1/T)
               \ll\frac{\sqrt{r\log(2r)}}T.
\end{aligned}
\end{equation}

\begin{proof}[Proof of the relative error in Theorem~\ref{rel}]
For large \(\tau\) take \(a=\gamma+\log\tau\) and \(r=r_\epsilon(\tau)\).
Then \(r\le e^\tau\le 50e^{-12}P<P/2500\) by \eqref{rsize} and
\eqref{range}. The two integrals in \eqref{qgap} are exactly
\begin{align*}
 \int_{(a,\infty)}e^{-r(v-a)}\dd\mu_{x,r}(v)
 &=e^{ra-K_\epsilon(r)}
   \frac{\#\{d\in\G:V_{\epsilon,d}>a\}}{|\D(x)|},\\
 \int_{(a,\infty)}e^{-r(v-a)}\dd\mu_r(v)
 &=e^{ra-K_\epsilon(r)}\Prob(V_\epsilon>a).
\end{align*}
Divide \eqref{qgap} by the second integral in view of \eqref{q}.
Restoring \(\D(x)\setminus\G\) by \eqref{restored} gives
\begin{align*}
 \left|\frac{\#\{d\in\D(x):V_{\epsilon,d}>a\}}
             {|\D(x)|\Prob(V_\epsilon>a)}-1\right|
 &\ll\frac{\sqrt{r\log r}}{T}\sqrt{\frac r{\log r}}+o(1/P)\\
 &\ll\frac rT\ll\frac{e^\tau}{P}.
\end{align*}
These are the two relative errors of \eqref{ratio}, by \eqref{twosigns}.

For bounded \(\tau>0\) and \(a=\gamma+\log\tau\ge0\), take \(r=1\) in
\eqref{qgap}. If \(a<0\), use the complementary inequality
\(-V_{\epsilon,d}\ge-a\) and apply the argument to \(-V_{\epsilon,d}\)
and \(-V_\epsilon\). The reflected measure uses \eqref{freq} at \(r=-1\).
Undoing the weight and adding the excluded fraction gives an absolute
error bounded by
\[
 \ll \exp\left(-\frac{2P}{\log_2 x}\right)+\frac1T
 \begin{cases}
 e^{K_\epsilon(1)-a}&(a\ge0),\\
 e^{K_\epsilon(-1)+a}&(a<0)
 \end{cases}
 \ll\frac1T .
\]
Both model probabilities are bounded below on bounded \(\tau\)-intervals
by \eqref{q} and monotonicity. This proves the relative estimate.
\end{proof}

\subsection{At a fixed distance from the endpoint}
The two integrals in \eqref{bfunctions} give explicit bounds at the
endpoints of \eqref{range}.

\begin{proposition}\label{edge}
As \(\tau\to\infty\) in \eqref{range}, let \(r=r_\epsilon(\tau)\)
and \(T=9P/10000\). Then
\[
 \frac{2\pi r/T}{e^{2\pi r/T}-1}-o(r/T)\ \le\
 \begin{cases}
 \Phi_x(\tau)/\Phi(\tau)&(\epsilon=+1),\\
 \Psi_x(\tau)/\Psi(\tau)&(\epsilon=-1)
 \end{cases}
 \ \le\ \frac{2\pi r/T}{1-e^{-2\pi r/T}}+o(r/T).
\]
\end{proposition}
\begin{proof}
Take \(a=\gamma+\log\tau=K_\epsilon'(r)\). Replacing \(f_r(a+v)\)
by \(f_r(a)\) when integrating the approximation error in \eqref{kernel}
costs at most
\begin{align*}
 &\int_\R |f_r(a+v)-f_r(a)|\left(\frac{\sin(Tv/2)}{Tv/2}\right)^2\dd v\\
 &\qquad\ll\int_\R\min\big(\sqrt{r\log r},\,r\log r\,|v|\big)
                         \min(1,(Tv)^{-2})\dd v\\
 &\qquad\ll\frac{r\log r}{T^2}\log\left(2+\frac{T}{\sqrt{r\log r}}\right)
        =o\left(\frac{\sqrt{r\log r}}T\right).
\end{align*}
Here we used Lemma~\ref{density} and split at \(1/T\) and
\(1/\sqrt{r\log r}\). Indeed, putting \(U=T/\sqrt{r\log r}\),
the error divided by \(\sqrt{r\log r}/T\) is
\(O(\log(2+U)/U)=o(1)\) since \(T\gg r\). It follows that
\begin{align*}
 &\int_\R H^\pm(v-a)\dd\mu_r(v)-e^{ra-K_\epsilon(r)}\Prob(V_\epsilon>a)\\
 &\qquad=f_r(a)\left(\int_\R H^\pm(v)\dd v-\frac1r\right)
                               +o\left(\frac{\sqrt{r\log r}}T\right).
\end{align*}
By \eqref{q}, \(f_r(a)\sim r e^{ra-K_\epsilon(r)}\Prob(V_\epsilon>a)\).
Since \(|\int_\R H^\pm(v)\dd v-1/r|\le2\pi/T\), \eqref{transferH} gives
\[
 \frac{\int_\R H^\pm(v-a)\dd\mu_{x,r}(v)}
      {e^{ra-K_\epsilon(r)}\Prob(V_\epsilon>a)}
     =r\int_\R H^\pm(v)\dd v+o(r/T).
\]
Apply \eqref{kernel} and \eqref{bfunctions}, and use \eqref{restored}
to account for the omitted discriminants.
\end{proof}

\begin{proof}[Completion of the proof of Theorem~\ref{rel}]
At the upper endpoint in \eqref{range}, equation \eqref{rsize} gives
\[
 \frac{2\pi r}T\longrightarrow
 \frac{2\pi\cdot50e^{-12-C_1}}{9/10000}=0.94576205\ldots .
\]
Since \(r_\epsilon(\tau)\) increases with \(\tau\), we have
\(2\pi r/T\le1\) throughout the range of large \(\tau\), for all
sufficiently large \(x\). The two functions of \(2\pi r/T\)
in Proposition~\ref{edge} are decreasing and increasing, respectively.
Thus both ratios lie between
\[
 \frac1{e-1}-o(1)>\frac12
 \qquad\text{and}\qquad
 \frac1{1-e^{-1}}+o(1)<2
\]
as \(\tau\to\infty\). For bounded \(\tau\) they tend uniformly to one.
\end{proof}

Combining \eqref{q} with \eqref{ratio} refines the three-moment estimate
\eqref{direct}. As \(\tau\to\infty\) in \eqref{range},
\begin{align*}
 &\log\frac{\#\{d\in\D(x):V_{\epsilon,d}>\gamma+\log\tau\}}{|\D(x)|}\\
 &\qquad=K_\epsilon(r)-r(\gamma+\log\tau)-\frac12\log\frac{2\pi r}{\log r}
                        +O\left(\frac{e^\tau}{P}\right)+o(1).
\end{align*}
Indeed the logarithm is Lipschitz on \([1/2,2]\). Thus Fourier inversion
also recovers the logarithmic correction, up to \(o(1)\) whenever
\(e^\tau=o(P)\).

\subsection{The contribution of the moment range}\label{oldheight}
We record what the preceding inversion gives with the moment
estimate of \cite[Theorem~3]{GS} alone. Its radius is
\[
 Z=\begin{cases}
 e^{-12}(\log x)\log_3 x/\log_2 x&\text{unconditionally},\\
 10^{-3}\log x&\text{under GRH}.
 \end{cases}
\]
Thus \((P/1000)/Z\) is \(e^{12}\log_2 x/50000\) unconditionally
and \(\log_2 x/50\) under GRH. With the old radius, we obtain for
\(0<\tau\le\log(50P)-\log_3 x-20\)
\[
 \left|\frac{\Phi_x(\tau)}{\Phi(\tau)}-1\right|
 +\left|\frac{\Psi_x(\tau)}{\Psi(\tau)}-1\right|
 \ll\frac{e^\tau}{Z}\ll\frac{e^\tau\log_2 x}{50P}.
\]
Indeed, take \(T=0.9Z\) and use the exceptional set of
\cite[Theorem~3]{GS}. For large \(\tau\), \eqref{rsize} gives
\(r\le0.4Z\), so \(|r+it|\le Z\) for \(|t|\le T\).
Replacing the normalization \(6x/\pi^2\) in \cite[Theorem~3]{GS}
by \(|\D(x)|=6x/\pi^2+O(\sqrt{x})\) changes the normalized tilted
transform by \(O(x^{-1/2})\), uniformly in \(t\), since the modulus
of the model transform is at most one. The moment error in
\eqref{transferH} is now
\(O((1+T/r)(\log x)^{-9})=o(1/T)\).
By \eqref{asymrate} and \eqref{q} each model tail is \(x^{-o(1)}\)
in this range. Hence restoring at most \(\sqrt{x}\) discriminants
costs \(O(x^{-1/2+o(1)})\) in relative terms. Dividing
\eqref{qgap} by \eqref{q} gives \(O(r/T)\) as before. The argument
with \(r=1\) and reflection covers bounded \(\tau\).

\section{The difference between the two tails}\label{difference}
We prove Theorem~\ref{diff}. The two signs in \eqref{localmom} differ
only in the term of weight \(1/(p+1)\). To isolate its contribution,
replace every \(X(p)\) by \(-X(p)\) in the definition of \(V_-\).
This preserves its law and gives the representation
\[
 V_-\ \stackrel{\rm law}{=}\ V_++\sum_p 2b_p\one_{\{X(p)=0\}}.
\]
Take \(r=r_+(\tau)\), so \(K_+'(r)=\gamma+\log\tau\).
For each prime \(p\), let
\[
 W_p=\sum_{\substack{\nu\ {\rm prime}\\\nu\ne p}}V_{+,\nu}
                +\sum_{\substack{\nu\ {\rm prime}\\\nu<p}}
                   2b_\nu\one_{\{X(\nu)=0\}} .
\]
The variable \(W_p\) is independent of \(X(p)\). Switching the local
factors in increasing order adds \(2b_p\) at step \(p\) precisely when
\(X(p)=0\). The shifts are nonnegative and summable, so telescoping gives
\[
 \Psi(\tau)-\Phi(\tau)=\sum_p
    \frac{\Prob(\gamma+\log\tau-2b_p<W_p\le\gamma+\log\tau)}{p+1}.
\]
Write \(f_{p,r}\) for the density of \(W_p\) after tilting by
\(e^{rW_p}/\EE e^{rW_p}\). The density estimates are justified below.
Independence gives
\[
 \frac{\EE e^{rW_p}}{\EE e^{rV_+}}
  =\frac1{D_{+,p}(r)}
      \prod_{\substack{\nu\ {\rm prime}\\\nu<p}}
                       \frac{D_{-,\nu}(r)}{D_{+,\nu}(r)}.
\]
Consequently, writing \(E_p\) for the contribution of \(p\) to
\(\Psi(\tau)/\Phi(\tau)-1\), we obtain
\begin{equation}\label{switch}
\begin{aligned}
 E_p&=\frac{\Prob(\gamma+\log\tau-2b_p<W_p\le\gamma+\log\tau)}
                  {(p+1)\Phi(\tau)}\\
 &=\frac{\displaystyle\prod_{\nu<p}\frac{D_{-,\nu}(r)}{D_{+,\nu}(r)}}
      {(p+1)D_{+,p}(r)}\,
   \frac{\displaystyle\int_0^{2b_p}e^{rv} f_{p,r}(\gamma+\log\tau-v)\dd v}
        {e^{r(\gamma+\log\tau)-K_+(r)}\Phi(\tau)} .
\end{aligned}
\end{equation}
The product runs over primes.

\subsection{A uniform local estimate}
We give the uniform version of Lemma~\ref{density} needed in
\eqref{switch}. Under the exponential tilt, allow either local
sign at each prime and omit one prime \(p\). The two extreme values
\(b_\nu\pm a_\nu\) and their original probabilities are independent
of the sign at \(\nu\). In the proof of \eqref{decay} at most one
prime in \(2W<\nu\le4W\) is lost. Thus, uniformly in the choices
of signs and the omitted prime,
\[
 \norm{f_{p,r}}_\infty\ll\sqrt{r\log r},\qquad
 \norm{f'_{p,r}}_\infty\ll r\log r\qquad(r\ge3).
\]

Fix \(0<\delta<1<A\) and suppose that \(\delta r\le p\le Ar\).
The local derivative bounds preceding \eqref{Gdiff} give, for
\(j=1,2\),
\[
 \left|\frac{\mathrm d^j}{\mathrm dr^j}
   \big(\log\EE e^{rW_p}-K_+(r)\big)\right|
 \ll p^{-j}+\sum_{\nu\ {\rm prime}}\frac{e^{-cr/\nu}}{\nu^{j+1}}
 \ll_\delta r^{-j}.
\]
The first term accounts for the omitted prime. The tilted mean
therefore differs from \(\gamma+\log\tau\) by \(O_\delta(1/r)\),
and the variance is \(K_+''(r)+O_\delta(1/r^2)\sim1/(r\log r)\).
Write \(m_p\) and \(\sigma_p^2\) for this tilted mean and variance,
and put \(\varphi(u)=e^{-u^2/2}/\sqrt{2\pi}\). We claim that
\[
 \sup_{\delta r\le p\le Ar}\ \sup_{u\in\R}
 \left|\sigma_p f_{p,r}(m_p+\sigma_p u)-\varphi(u)\right|=o(1).
\]
Indeed, let \(\phi_{p,r}\) be the characteristic function of
\((W_p-m_p)/\sigma_p\) under the tilt. The sum of the third absolute
central moments divided by \(\sigma_p^3\) is
\(O_\delta((\log r)^{3/2}/\sqrt r)\). The argument of
Lemma~\ref{density} therefore gives
\(\phi_{p,r}(t)\to e^{-t^2/2}\) uniformly in \(p\) on every compact
\(t\)-interval. By \eqref{decay} with one prime omitted,
\[
 |\phi_{p,r}(t)|\ll e^{-ct^2}\quad (|t|\le r\sigma_p),\qquad
 \int_{|t|>r\sigma_p}|\phi_{p,r}(t)|\dd t
 \ll \sigma_p\int_r^\infty e^{-cv/\log v}\dd v=o(1)
\]
uniformly in \(p\). Since \(r\sigma_p\to\infty\) uniformly, the
characteristic functions converge in \(L^1(\R)\) uniformly in \(p\).
Fourier inversion proves the claim. Moving from \(m_p\) to
\(\gamma+\log\tau-v\), for \(0\le v\le2b_p\), costs at most
\[
 O_\delta\!\left((1/r+1/p^2)\norm{f'_{p,r}}_\infty\right)
   =O_\delta(\log r)=o(\sqrt{r\log r}).
\]
Consequently
\begin{equation}\label{mixedlimit}
 f_{p,r}(\gamma+\log\tau-v)\sim \sqrt{\frac{r\log r}{2\pi}}
 \qquad(\delta r\le p\le Ar,\ 0\le v\le2b_p).
\end{equation}

\Needspace{7\baselineskip}
\subsection{Summing the local contributions}
By \(D_{+,p}(r)\ge e^{rc_p}/3\) and \(c_p-2b_p=\log(1+1/p)\),
\begin{equation}\label{switchbound}
 0\le\frac{D_{-,p}(r)}{D_{+,p}(r)}-1
 =\frac{e^{2rb_p}-1}{(p+1)D_{+,p}(r)}
 \ll r p^{-3}e^{-cr/p}.
\end{equation}
It follows uniformly in \(p\) that
\[
 0\le\log\prod_{\nu<p}\frac{D_{-,\nu}(r)}{D_{+,\nu}(r)}
 \ll r\sum_{n\ge2} n^{-3}e^{-cr/n}\ll\frac1r.
\]
For every \(p\), the numerator integral in \eqref{switch} is at most
\(2b_p e^{2rb_p}\norm{f_{p,r}}_\infty\). By \eqref{q} this gives
\(E_p\ll rp^{-3}e^{-cr/p}\).
For \(\delta r\le p\le Ar\), we have \(2b_p\sim p^{-2}\),
\(rb_p=o(1)\) and \(D_{+,p}(r)\sim\cosh(r/p)\), all uniformly.
Thus \eqref{mixedlimit} and \eqref{q} yield
\[
 E_p\sim\frac{2b_p}{(p+1)\cosh(r/p)}
        \frac{\sqrt{r\log r/(2\pi)}}{\sqrt{\log r/(2\pi r)}}
     \sim\frac{r}{p^3\cosh(r/p)} .
\]
The prime number theorem and the substitution \(v=r/t\) give
\begin{align*}
 r\log r\sum_{\delta r\le p\le Ar}E_p
  &\sim r^2\log r\int_{\delta r}^{Ar}\frac{\dd t}{t^3\cosh(r/t)\log t}\\
  &=\int_{1/A}^{1/\delta}\frac{v}{\cosh v}
              \frac{\log r}{\log r-\log v}\dd v
   \ \longrightarrow\ \int_{1/A}^{1/\delta} v\sech v\dd v .
\end{align*}
With the same normalization the primes \(p>Ar\) contribute \(O(A^{-2})\).
Those below \(\sqrt r\) give \(o(1)\), and splitting the intervening range
\(\sqrt r\le p<\delta r\) into dyadic intervals gives a bound
\(O(\sum_{j\ge0}(2^j/\delta)^2 e^{-c2^j/\delta})\).
Taking \(r\to\infty\) first, then \(\delta\downarrow0\) and \(A\to\infty\), gives
\[
 r\log r\left(\frac{\Psi(\tau)}{\Phi(\tau)}-1\right)
 \longrightarrow \int_0^\infty v\sech v\dd v
 =2\sum_{n\ge0}\frac{(-1)^n}{(2n+1)^2}=2G_{\rm Cat}.
\]
The series follows by expanding \(2e^{-v}/(1+e^{-2v})\), with absolute
convergence after integration against \(v\dd v\). This proves
\eqref{diffmodel} by \eqref{rsize}. Finally, \eqref{ratio} gives
\[
 \frac{\Psi_x(\tau)}{\Phi_x(\tau)}-\frac{\Psi(\tau)}{\Phi(\tau)}
 =\frac{\Psi(\tau)}{\Phi(\tau)}
   \frac{\Psi_x(\tau)/\Psi(\tau)-\Phi_x(\tau)/\Phi(\tau)}
        {\Phi_x(\tau)/\Phi(\tau)}.
\]
Under the respective conditions in \eqref{diffarith} we have
\[
 \tau e^\tau\left|
 \frac{\Psi_x(\tau)}{\Phi_x(\tau)}-\frac{\Psi(\tau)}{\Phi(\tau)}
 \right|\ll
 \begin{cases}
 \dfrac{\tau e^{2\tau}}{\log x\log_3 x}&\text{unconditionally},\\[5pt]
 \dfrac{\tau e^{2\tau}}{\log x\log_2 x}&\text{under GRH},
 \end{cases}
 \ \longrightarrow\ 0 .
\]
This proves \eqref{diffarith}.\hfill\(\square\)

\Needspace{18\baselineskip}
\subsection{The second term in the tail ratio}\label{refinement}

To obtain the next term it suffices to compare the two tilted
densities directly. The value of the density at the saddle then
cancels in \eqref{switch}, so we need no rate of convergence in
\eqref{localclt}.

\begin{proposition}\label{secondratio}
Put
\[
 I_j=\int_0^\infty v\sech v\,(\log v)^j\dd v\quad(j=0,1),\qquad
 \kappa=C_1+C_2+\frac{C_1^2}{2}+\frac{I_1}{I_0}.
\]
Thus \(I_0=2G_{\rm Cat}\) and \(\kappa\approx0.67115534\). As \(\tau\to\infty\),
\begin{equation}\label{ratiosecond}
 \frac{\Psi(\tau)}{\Phi(\tau)}-1
 =\frac{2G_{\rm Cat}\,e^{C_1-\tau}}{\tau}
  \left(1+\frac{\kappa}{\tau}+O(\tau^{-2})\right).
\end{equation}
As \(\tau\to\infty\) in \eqref{range}, with \(P\) as in
\eqref{parameters}, we have
\[
 \frac{\Psi_x(\tau)}{\Phi_x(\tau)}-1
 =\frac{2G_{\rm Cat}\,e^{C_1-\tau}}{\tau}
 \left(1+\frac{\kappa}{\tau}
 +O\left(\frac{1}{\tau^2}+\frac{\tau e^{2\tau}}{P}\right)\right).
\]
In particular, the error in parentheses is \(o(1/\tau)\) if
\(\tau^2 e^{2\tau}=o(P)\).
\end{proposition}

\begin{proof}
Keep \(r=r_+(\tau)\) and put \(a=K_+'(r)\), \(L=\log r\).
Write \(f_r\) for the tilted density of \(V_+\).
For each of the two local laws at a prime \(q\), call the outcome
arising from \(X(q)=0\) the third outcome. Its probabilities after
tilting are
\[
 \pi_+=\frac{1}{(q+1)D_{+,q}(r)},\qquad
 \pi_-=\frac{e^{2rb_q}}{(q+1)D_{-,q}(r)}.
\]
By \eqref{switchbound}, with \(u_q=D_{-,q}(r)/D_{+,q}(r)-1\),
\[
 \pi_+\ll q^{-1}e^{-cr/q},\qquad
 0\le\pi_- -\pi_+=\frac{(1-\pi_+)u_q}{1+u_q}
                \ll rq^{-3}e^{-cr/q}.
\]
Given that the outcome is one of the two extreme values, the tilted
two-point law is the same for both signs. Couple those values
identically on the common mass \(1-\pi_-\), and couple the third
outcomes on mass \(\pi_+\). The expected absolute displacement at
\(q\) is then at most
\[
 2b_q\pi_+ + O\left(\frac{\pi_- -\pi_+}{q}\right)
 \ll (q^{-3}+rq^{-4})e^{-cr/q}.
\]
The sum of these bounds over \(q<p\) is \(O(r^{-2})\).

The tilted density of the sum of the remaining variables, with any
choice of signs and at most two primes omitted, has derivative
\(O(rL)\) uniformly, by the argument for \eqref{decay}.
If \(g\) is such a density, replacing a local variable \(Y\) by
\(Y'\) changes its convolution with \(g\) at any point by at most
\(\norm{g'}_\infty\EE|Y-Y'|\) for any coupling. First omit \(p\),
at a cost \(O(rL/p)\), then switch the primes \(q<p\) one at a time.
Including a shift of at most \(2b_p\) gives
\[
 \sup_{0\le v\le 2b_p}|f_{p,r}(a-v)-f_r(a)|
 \ll rL(p^{-1}+r^{-2}).
\]
For \(p\ge r/L^2\) the relative error here is \(O(L^{5/2}/\sqrt r)\)
by \eqref{localclt}. Retaining the density in \eqref{q} gives
\[
 e^{ra-K_+(r)}\Phi(\tau)
 =\frac{f_r(a)}{r}\left(1+O\left(\sqrt{L/r}\right)\right).
\]
In this range \(rb_p\ll L^4/r\) and
\(D_{+,p}(r)=\cosh(r/p)(1+O(L^4/r))\), since
\(a_p=1/p+O(p^{-3})\) and \(|(\log\cosh)'|\le1\).
The product in \eqref{switch} is \(1+O(1/r)\). Thus
\[
 E_p=\frac{r}{p^3}\sech(r/p)
       \left(1+O\left(\frac{L^{5/2}}{\sqrt r}\right)\right)
       \qquad(p\ge r/L^2).
\]
The remaining primes contribute \(O(r e^{-cL^2})\) by the bound
following \eqref{switchbound}.

For \(F(t)=rt^{-3}\sech(r/t)\) we have
\[
 |F'(t)|\ll rt^{-4}(1+r/t)e^{-r/t},\qquad
 \int_{r/L^2}^\infty t|F'(t)|\dd t\ll 1/r .
\]
Partial summation with the prime number theorem in the form
\(\pi(t)=\operatorname{Li}(t)+O(t/(\log t)^3)\) now yields
\begin{align*}
 \sum_{p\ge r/L^2}F(p)
 &=\int_{r/L^2}^\infty\frac{F(t)}{\log t}\dd t
       +O\left(\frac{1}{rL^3}\right)\\
 &=\frac1r\int_0^{L^2}\frac{v\sech v}{L-\log v}\dd v
       +O\left(\frac{1}{rL^3}\right)
 =\frac{1}{rL}\left(I_0+\frac{I_1}L+O(L^{-2})\right).
\end{align*}
Indeed \(L-\log v\ge L/2\) on the interval for large \(r\), and
\(v\sech v\,(\log v)^2\) is integrable. The relative error in
\(E_p\) is \(o(L^{-2})\), so the last expression also equals
\(\sum_p E_p\) up to \(O(1/(rL^3))\). Finally \eqref{rsize} gives
\[
 \frac{1}{rL}=\frac{e^{C_1-\tau}}{\tau}
 \left(1+\frac{C_1+C_2+C_1^2/2}{\tau}+O(\tau^{-2})\right).
\]
This proves \eqref{ratiosecond}. By Theorem~\ref{rel}, passing to the
arithmetic ratio costs \(O(e^\tau/P)\) in absolute terms, giving
the asserted error after division by the leading term.
\end{proof}

\appendix
\section{A short proof in the original range}\label{shortversion}
We give a direct proof of Theorem~4 of Granville and Soundararajan
\cite{GS}. The inputs are their arithmetic estimates and the
derivative estimates of Lemma~\ref{Kexp}. The counting argument uses
three real powers and is independent of Proposition~\ref{moments}
and of the random model.
Suppose \(e\le A\le\log_2 x\) and
\[
 0<\tau\le
 \begin{cases}
 \log_2 x+\log_4 x-\log_2 A-20 & \text{unconditionally},\\
 \log_2 x+\log_3 x-\log_2 A-20 & \text{under GRH}.
 \end{cases}
\]
We shall prove
\begin{equation}\label{orig}
 \begin{aligned}
 \log\Phi_x(\tau)&=-\frac{e^{\tau-C_1}}{\tau}
     \left(1+O\left(\frac1A+\frac1\tau\right)\right),\\
 \log\Psi_x(\tau)&=-\frac{e^{\tau-C_1}}{\tau}
     \left(1+O\left(\frac1A+\frac1\tau\right)\right).
 \end{aligned}
\end{equation}

\paragraph{Two arithmetic estimates.}
Use \(10A\le(\log_2 x)^{10}\) in \cite[\S8]{GS}. With \(P\) as
in \eqref{parameters}, take
\[
 y=\begin{cases}
 (10A)^2\log x\log_3 x & \text{unconditionally},\\
 e(10A)^3\log x\log_2 x & \text{under GRH}.
 \end{cases}
\]
For \(\epsilon=\pm1\) let
\[
 Y_d=\epsilon\log L(1,\chi_d;y)
       -\frac{1-\epsilon}2\sum_{p\le y}\log(1-p^{-2}),\qquad
 K_y(s)=\sum_{p\le y}\log D_{\epsilon,p}(s),
\]
with \(D_{\epsilon,p}\) as in \eqref{localmom}. For
\(1\le s\le 50P/(10^6\log(10A))\), equations (6.1), (8.1) and the last
paragraph of p.~1023 of \cite{GS} give
\begin{equation}\label{appmom}
 M_y(s):=\frac{1}{|\D(x)|}\sum_{d\in\D(x)}e^{sY_d}
 =e^{K_y(s)}\left(1+O\left((\log x)^{-10}\right)\right).
\end{equation}
Indeed, in \cite[(8.1)]{GS} and its GRH counterpart take
\(z=\epsilon s\) and multiply both sides by
\(\prod_{p\le y}(1-p^{-2})^{-(1-\epsilon)s/2}\).
This rescales the main term and the error by the same positive
factor. To see the main term directly, write the resulting local
factor \(f(\chi_d(p))\) as a quadratic polynomial on \(0,1,-1\).
The square terms contribute locally
\[
 f(0)+\frac{p}{p+1}\left(\frac{f(1)+f(-1)}2-f(0)\right)
  =\frac{p e^{sb_p}\cosh(sa_p)+e^{(1-\epsilon)sb_p}}{p+1}.
\]
Deleting \(d=1\) in \cite[(6.1)]{GS} changes each character sum
by at most one. Before summing over coefficients, this is absorbed
by the \(O(\sqrt{x}\,2^{\omega(n)})\) error for a square \(n\)
and by the upper bound for each nonsquare sum in the proofs of
\cite[Theorems~6.1 and~6.2]{GS}. Finally, replacing \(6x/\pi^2\)
by \(|\D(x)|\) in the denominator costs a relative \(O(x^{-1/2})\),
which is absorbed in \eqref{appmom}.

The proof of \cite[Proposition~8.2]{GS} also gives
\begin{equation}\label{appexc}
 \frac1{|\D(x)|}\#\left\{d\in\D(x):
 |V_{\epsilon,d}-Y_d|>\frac1{A\log_2 x}\right\}
 \le \exp\left(-\frac{P}{20\log_2 x}\right).
\end{equation}
We verify the constants below.

\paragraph{The three powers.}
For large \(\tau\) put
\[
 w=\frac1{A\log_2 x}+\frac1{\tau^2},\qquad
 K_y'(r)=\gamma+\log\tau+2w.
\]
To locate \(r\), note that for \(p>y\) and \(2\le s\le y\) the
logarithmic derivative of \(D_{\epsilon,p}(s)\) is bounded in absolute
value by \(2b_p+a_p\tanh(sa_p)\le5s/p^2\). Hence
\[
 |K_y'(s)-K_\epsilon'(s)|\le\frac{10s}{y\log y},
 \qquad 0<K_y''(s)\le K_\epsilon''(s)\ll 1/s .
\]
At \(s=e^{\tau\pm2}\) the first bound is at most \(0.01/(A\tau)\),
whereas Lemma~\ref{Kexp} gives
\[
 K_\epsilon'(e^{\tau\pm2})-\gamma-\log\tau
   =\frac{\pm2+C_1}{\tau}+O(\tau^{-2}).
\]
Since \(\tau\le(1+o(1))\log_2 x\), there is a unique solution
\(e^{\tau-2}<r<e^{\tau+2}\). Substituting into the derivative expansion
and using the range of \(\tau\) gives
\begin{align*}
 \log r&=\tau-C_1+O(1/A+1/\tau),\\
 r+\tau^3&\le e^{\tau+3}\le\frac{50e^{-17}P}{\log A}
                   <\frac{50P}{10^6\log(10A)}.
\end{align*}
The local derivative bound is \(O((1+s)/p^2)\) down to \(s=0\), so
\(K_y(r)=K_\epsilon(r)+O(r^2/(y\log y))\) by integration.
Using \eqref{exprate} and the equation for \(r\), we obtain
\begin{equation}\label{apprate}
 K_y(r)-r(\gamma+\log\tau)
 =-\frac{e^{\tau-C_1}}{\tau}
       \left(1+O\left(\frac1A+\frac1\tau\right)\right).
\end{equation}

To count discriminants, subtract the two outer sums from the moment
of order \(r\). The result is
\begin{align*}
 &\frac1{|\D(x)|}
 \sum_{\substack{d\in\D(x)\\w<Y_d-\gamma-\log\tau<3w}}e^{rY_d}\\
 &\qquad\ge M_y(r)-e^{\tau^3(\gamma+\log\tau+w)}M_y(r-\tau^3)
                  -e^{-\tau^3(\gamma+\log\tau+3w)}M_y(r+\tau^3).
\end{align*}
By \eqref{appmom} and Taylor's formula, each subtracted term divided by
\(M_y(r)\) is at most
\[
 \exp\left\{-\tau^3w+O\left(\frac{\tau^6}{r}+(\log x)^{-10}\right)\right\}
 \le e^{-\tau/2}.
\]
Thus at least half the weight lies in this interval.
Removing the weights and applying \eqref{appexc} yields
\begin{align*}
 &\tfrac12 M_y(r)e^{-r(\gamma+\log\tau+3w)}
                 -\exp\left(-\frac{P}{20\log_2 x}\right)\\
 &\qquad\le\frac{\#\{d\in\D(x):V_{\epsilon,d}>\gamma+\log\tau\}}{|\D(x)|}\\
 &\qquad\le M_y(r)\exp\left\{-r\left(\gamma+\log\tau
             -\frac1{A\log_2 x}\right)\right\}
                 +\exp\left(-\frac{P}{20\log_2 x}\right).
\end{align*}
Each local logarithm is convex and vanishes at zero, so
\[
 K_y(r)-rK_y'(r)\ge K_\epsilon(r)-rK_\epsilon'(r)
                   =-(1+o(1))r/\log r.
\]
The lower bound before subtracting the exceptional fraction is thus at
least \(e^{-5r/\tau}\). This fraction is negligible since
\(5r/\tau\le5e^2e^\tau/\tau<P/(200\log_2 x)\).
Now \(rw\ll(r/\tau)(1/A+1/\tau)\), and \eqref{apprate} gives
\eqref{orig} for the two signs. Monotonicity covers bounded \(\tau\).

\paragraph{Constants in the exceptional set estimate.}
By \cite[Proposition~2.2]{GS} with parameter \(10\), truncation at
\((\log x)^{80}\) costs \(O((\log_2 x)^2/\log x)\) in the logarithm
outside \(O(x^{1/5})\) exceptions. The higher prime powers and the
adjustment of \(\zeta(2)\) cost \(O(1/y)\). It remains to bound
\(\sum_{y<p\le(\log x)^{80}}\chi_d(p)/p\).

Unconditionally, take in \cite[Lemma~8.1]{GS}
\[
 k=\left\lfloor\frac{\log x\log_3 x}{1000\log_2 x}\right\rfloor,
 \qquad l=\left\lfloor\frac{\log_3 x}{2\log 2}\right\rfloor.
\]
Multiplying the moment bound by \((10A\log_2 x)^{2k}/|\D(x)|\)
bounds the proportion for which the absolute value of the sum exceeds
\(1/(10A\log_2 x)\) by
\[
 \ll (0.003)^k+
 \exp\left\{\left(-\frac1{16\log 2}+0.03+o(1)\right)
                 \frac{\log x\log_3 x}{2^l}\right\}.
\]
Here \(k=\lfloor P/(20\log_2 x)\rfloor\),
\(-1/(16\log2)+0.03<-0.06\), \(\log y\sim\log_2 x\),
\((\log x)^{80}\le y^{100}\), and
\(k\log(10A\log_2 x)=o((\log x\log_3 x)/2^l)\).

Under GRH split the sum into the nonempty intervals
\(y_j<p\le\min(ey_j,(\log x)^{80})\), where
\[
 y_j=(10A)^3e^j\log x\log_2 x,\qquad
 k=\left\lfloor\frac{\log x}{50(\log(10A)+j/3+1)}\right\rfloor,
 \qquad j\ge1.
\]
At threshold \(e^{-j/3}/(10A\log_2 x)\), the conditional part of the
same lemma bounds the proportion for each interval by
\begin{align*}
 &\ll \left(\frac{e^{-j/3}}{250A(\log(10A)+j/3+1)}\right)^k\\
 &\qquad + x^{-1/5+o(1)}\exp\{2k(\log(20A)+j/3)\}
 \ll x^{-0.019}.
\end{align*}
There are \(O(\log_2 x)\) intervals, and
\(\sum_{j\ge1}e^{-j/3}<3\). Both cases therefore give
\eqref{appexc}.\hfill\(\square\)

\clearpage
\begingroup
\small
\phantomsection

\endgroup

\addcontentsline{toc}{section}{References}
\markboth{References}{References}
\begin{thebibliography}{DDLL}
\setlength{\itemsep}{4pt}
\bibitem[CL]{CL}
E. Carneiro and F. Littmann,
\href{https://doi.org/10.1007/s00041-013-9273-6}{Entire approximations for a class of truncated and odd functions},
\emph{J. Fourier Anal. Appl.} \textbf{19} (2013), 967--996.

\bibitem[DDLL]{DDLL}
P. Darbar, C. David, M. Lal\'in and A. Lumley,
\href{https://doi.org/10.1112/jlms.12996}{Asymmetric distribution of extreme values of cubic \(L\)-functions at \(s=1\)},
\emph{J. Lond. Math. Soc.} (2) \textbf{110} (2024), e12996.

\bibitem[DM]{DM}
P. Darbar and G. Maiti,
\href{https://doi.org/10.1007/s00208-025-03187-6}{Large values of quadratic Dirichlet \(L\)-functions},
\emph{Math. Ann.} \textbf{392} (2025), 4573--4605.
\href{https://arxiv.org/abs/2406.01519v2}{arXiv:2406.01519v2}.

\bibitem[D]{Dong}
Z. Dong,
\href{https://doi.org/10.1007/s10998-023-00522-9}{On the distribution of large values of \(\lvert\zeta(1+it)\rvert\)},
\emph{Period. Math. Hungar.} \textbf{87} (2023), 374--393.

\bibitem[DWZ]{DWZ}
Z. Dong, W. Wang and H. Zhang,
\href{https://doi.org/10.1112/mtk.12205}{Distribution of Dirichlet \(L\)-functions},
\emph{Mathematika} \textbf{69} (2023), 719--750.

\bibitem[G]{Gold}
L. Goldmakher,
\href{https://doi.org/10.4153/CJM-2010-047-9}{Character sums to smooth moduli are small},
\emph{Canad. J. Math.} \textbf{62} (2010), 1099--1115.

\bibitem[GR]{GR}
S. W. Graham and C. J. Ringrose, Lower bounds for least quadratic nonresidues,
in \emph{Analytic Number Theory} (Allerton Park, IL, 1989), Progr. Math.
\textbf{85}, Birkh\"auser, Boston, 1990, 269--309.

\bibitem[GV]{GV}
S. W. Graham and J. D. Vaaler,
\href{https://doi.org/10.1090/S0002-9947-1981-0607121-1}{A class of extremal functions for the Fourier transform},
\emph{Trans. Amer. Math. Soc.} \textbf{265} (1981), 283--302.

\bibitem[GL]{GL}
A. Granville and Y. Lamzouri,
\href{https://doi.org/10.1007/s10986-021-09530-z}{Large deviations of sums of random variables},
\emph{Lith. Math. J.} \textbf{61} (2021), 345--372.
\href{https://arxiv.org/abs/2104.02048v2}{arXiv:2104.02048v2}.

\bibitem[GS1]{GS}
A. Granville and K. Soundararajan,
\href{https://doi.org/10.1007/s00039-003-0438-3}{The distribution of values of \(L(1,\chi_d)\)},
\emph{Geom. Funct. Anal.} \textbf{13} (2003), 992--1028.
\href{https://doi.org/10.1007/s00039-004-0456-9}{Errata}, \textbf{14} (2004), 245--246.

\bibitem[GS2]{GSz}
A. Granville and K. Soundararajan,
\href{https://arxiv.org/abs/math/0501232}{Extreme values of \(\lvert\zeta(1+it)\rvert\)},
in \emph{The Riemann Zeta Function and Related Themes}, Ramanujan Math.
Soc. Lect. Notes Ser. \textbf{2}, Ramanujan Math. Soc., Mysore, 2006,
65--80.

\bibitem[L]{Lam}
Y. Lamzouri,
\href{https://doi.org/10.1017/S030500412610228X}{A note on large values of Dirichlet \(L\)-functions for characters of fixed order at \(1/2<\sigma\le1\)},
\emph{Math. Proc. Cambridge Philos. Soc.}, First View (2026), 1--7.
\href{https://arxiv.org/abs/2606.09818}{arXiv:2606.09818}.

\bibitem[M]{Mine}
M. Mine,
\href{https://doi.org/10.2969/jmsj/88888888}{Large deviations for values of \(L\)-functions attached to cusp forms in the level aspect},
\emph{J. Math. Soc. Japan} \textbf{75} (2023), 941--981.
\href{https://arxiv.org/abs/2105.05570}{arXiv:2105.05570}.

\bibitem[PX]{PX}
X. Peng and X. Xiao,
\href{https://doi.org/10.1007/s10986-026-09721-6}{Discrepancy bounds for the distribution of \(L(\sigma,\chi_d)\)},
\emph{Lith. Math. J.} \textbf{66} (2026), 258--272.

\bibitem[W]{Wu}
J. Wu,
\href{https://doi.org/10.1016/j.jnt.2006.07.004}{Note on a paper by A. Granville and K. Soundararajan},
\emph{J. Number Theory} \textbf{123} (2007), 329--351.
\end{thebibliography}
\end{document}